%% file: free-factors-note.tex
\documentclass[11pt,a4paper]{article}

\usepackage{fafu}[=v2]

\usepackage[margin=2.5cm]{geometry} 

\usepackage{setspace}
\usepackage[skip=6pt,indent=1em]{parskip}
\usepackage{indentfirst}

\numberwithin{theorem}{section}

\shareequations

\usepackage[hidelinks]{hyperref}  

\boxenv{theorem,lemma,proposition,corollary,conjecture}
\lineenv{proof,example,remark}

\newcommand{\cdotc}[1][]{\mathbin{\cdot_{c\ifstrempty{#1}{}{,#1}}}}

\title{Von Neumann algebras of limit groups and free complementation}
\author{Łukasz Grabowski, Melchior Wirth}
\date{\today}

\begin{document}

\maketitle
\begin{abstract}
We show that the group von Neumann algebra of every nonabelian limit group is isomorphic to the free group factor. Furthermore, for a tracial free product $M=M_1\ast\ldots\ast M_n$ and Haar unitaries $a_i\in M_i$, we show that if $W\in F_n$ is a nontrivial word which is neither a proper power nor conjugate to a power of a canonical generator, then the von Neumann algebra generated by $W(a_1,\ldots,a_n)$ has a free complement consisting of a free product of unitary conjugates of the original summands. We establish an analogous result for weighted sums of free semicircular elements. In particular, we show that the maximal amenable MASAs constructed by Boutonnet and Popa are freely complemented.
\end{abstract}

\section{Introduction}

In this paper we study group von Neumann algebras of limit groups and free complementation in tracial free products.


Recall that a finitely generated group $G$ is called a \emph{limit group} if for every finite subset $E\subseteq G$ there exists a homomorphism from $G$ into a free group whose restriction to $E$ is injective. Our first main result is the following.

\begin{theorem}\label{thm:limit-groups}
Let $G$ be a nonabelian limit group. Then
$$
    L(G)\cong L(F_\infty)\cong L(F_2).
$$
\end{theorem}

Shlyakhtenko has already treated several important examples, including cyclic doubles over maximal cyclic subgroups and single extensions of maximal cyclic centralizers of free groups \cite[Section~7]{ShlyakhtenkoSemicircular}. To pass to arbitrary finitely generated subgroups of a tower of extensions of centralizers, we keep track of the grading over the ambient group at each step.

An important ingredient in the proof of Theorem~\ref{thm:limit-groups} is the following relative version of free absorption.

\begin{theorem}\label{thm:limit-group-absorption}
Let $G$ be a nonabelian limit group and let $A,B_1,\ldots,B_k$ be abelian subgroups of $G$. Then there exists a trace-preserving isomorphism
$$
    \Phi\colon L(G)\to L(G)\ast L(F_\infty)
$$
which fixes $L(A)$ pointwise and acts on each $L(B_j)$ by unitary conjugation.

Moreover, given a finite subset $E\subseteq G$ and $\eps>0$, the isomorphism $\Phi$ can be chosen so that $\|\Phi(g)-g\|<\eps$ for every $g\in E$ and the implementing unitaries have distance less than $\eps$ from $1$.
\end{theorem}

We now turn to free complementation in tracial free products. A von Neumann subalgebra $A$ of a tracial von Neumann algebra $M$ is called \emph{freely complemented} if there exists a von Neumann subalgebra $B\subset M$ such that $M=A\ast B$, i.e., $A$ and $B$ are freely independent and together generate $M$.

A problem posed by Popa asks whether every maximal amenable von Neumann subalgebra of a free group factor is freely complemented \cite[Question~5.5]{PopaCoarseDecomposition}. In particular, Popa singled out the case of subalgebras arising from maximal cyclic subgroups of free groups as a test case for this problem \cite[Slide 6]{PopaConundrum}. Recall that if $W\in F_n$ is a nontrivial word which is not a proper power, then $L(\langle W\rangle)$ is maximal amenable in $L(F_n)$ \cite{PopaMaximal,BoutonnetCarderi}.

Recent progress on the free complementation problem includes the work of Boschert, Davis and Hiatt \cite{BoschertDavisHiatt}, who established free complementation for a class of subalgebras obtained by cutting and pasting free summands. Shlyakhtenko \cite{ShlyakhtenkoFuchsian} established free complementation for the commutator of the two generators of $F_2$, obtaining as an application the identification of the von Neumann algebras of closed orientable surface groups of genus at least two with free group factors.

Building on the recent solution of the free group factor isomorphism problem \cite{OpenAI}, Shlyakhtenko \cite{ShlyakhtenkoSemicircular} developed free absorption results and, in the second version of his preprint, established free complementation for maximal cyclic subgroups of free groups and for the radial MASA. Our approach is closely related to these developments, but also allows us to treat regular cocycles on groups with relations.

Recall that a unitary $u$ in a tracial von Neumann algebra $(M,\tau)$ is called a \emph{Haar unitary} if $\tau(u^k)=0$ for every nonzero $k\in\ZZ$. We say that unitaries $a_1,\ldots,a_n$ are \emph{free Haar generators} of $M$ if they are freely independent Haar unitaries and generate $M$ as a von Neumann algebra. Equivalently, $\tau(U(a_1,\ldots,a_n))=0$ for every nontrivial word $U\in F(X_1,\ldots,X_n)$ and $W^\ast(a_1,\ldots,a_n)=M$.

We establish the following free complementation result for subalgebras arising from words in Haar unitaries.

\begin{theorem}\label{thm:main}
Let $M_1,\ldots,M_n$, $n\geq 2$, be von Neumann algebras equipped with faithful normal tracial states, and put $M:=M_1\ast\ldots\ast M_n$. For each $i=1,\ldots,n$, let $a_i\in M_i$ be a Haar unitary.

Let $W\in F(X_1,\ldots,X_n)$ be a nontrivial word which is neither a proper power nor conjugate to a power of one of the generators $X_i$.

Then there exist unitaries $v_1,\ldots,v_n\in W^\ast(a_1,\ldots,a_n)$ such that
$$
    M=W^\ast(W(a_1,\ldots,a_n))
      \ast v_1M_1v_1^\ast
      \ast\ldots\ast
      v_nM_nv_n^\ast.
$$
\end{theorem}

Our next result is a semicircular analogue of Theorem~\ref{thm:main}.

\begin{theorem}\label{thm:free_complement}
Let $M_1,M_2$ be tracial von Neumann algebras and put $M:=M_1\ast M_2$. Let $X_i\in M_i$ be standard semicircular elements, put $P:=W^\ast(X_1,X_2)$, and let $a=(a_1,a_2)\in\RR^2$ be a unit vector with $a_1,a_2\neq 0$. Then, writing $Z:=a_1X_1+a_2X_2$, there exist unitaries $v_1,v_2\in P$ such that
$$
    M=W^\ast(Z)\ast v_1M_1v_1^\ast\ast v_2M_2v_2^\ast.
$$
\end{theorem}

Theorem~\ref{thm:free_complement} yields free complementation for the family of maximal amenable MASAs of radial type constructed by Boutonnet and Popa \cite{BoutonnetPopa}, thereby settling another of the test cases for the free complementation problem proposed by Popa \cite[Slide~8]{PopaConundrum}. More generally, we obtain the following consequence.

\begin{corollary}\label{cor:semicircular-sums}
Let $(M_j)_{j\in J}$ be a family of tracial von Neumann algebras, let $X_j\in M_j$ be standard semicircular elements, and let $(t_j)_{j\in J}$ be a square-summable family of real numbers with at least two nonzero entries. Then $W^\ast(\sum_{j\in J}t_jX_j)$ is freely complemented in $\ast_{j\in J}M_j$.
\end{corollary}

Indeed, one can partition the indices into two subsets on each of which at least one coefficient is nonzero and normalize the two partial sums. For a detailed proof, see the end of Section~9.

As a consequence of Theorem~\ref{thm:main}, we recover Shlyakhtenko's affirmative answer to Popa's question for maximal cyclic subgroups of free groups \cite[Theorem~6.5 and Corollary~6.6]{ShlyakhtenkoSemicircular}.

\begin{corollary}\label{cor:cyclic}
Let $n\geq 2$ and let $w\in F_n$ be nontrivial. The following conditions are equivalent:
\begin{enumerate}
    \item $w$ is not a proper power.
    \item $w$ belongs to a free Haar generating family of $L(F_n)$ consisting of $n$ elements.
    \item There exists an automorphism of $L(F_n)$ taking $w$ to one of the canonical generators of $F_n$.
\end{enumerate}
\end{corollary}

\begin{proof}
The implication $(3)\implies(2)$ is clear. For $(2)\implies(1)$, note that if $w=u^k$ for some $k\geq 2$, then $W^\ast(w)$ is properly contained in the abelian algebra $W^\ast(u)$, whereas the von Neumann algebra generated by a member of a free Haar generating family is maximal abelian.

Now suppose that $w$ is not a proper power. If $w$ is conjugate to a canonical generator or its inverse, the assertion is immediate. Otherwise, applying Theorem~\ref{thm:main} to $w$ and to the primitive word $p:=X_1X_2$, we obtain free product decompositions $L(F_n)=W^\ast(w)\ast B_w=W^\ast(p)\ast B_p$, where both $B_w$ and $B_p$ are isomorphic to $L(F_n)$. Consequently, there exists an automorphism of $L(F_n)$ taking $w$ to $p$. Since $p$ is primitive, this establishes $(1)\implies(3)$.
\end{proof}

Another application of Theorem~\ref{thm:main} concerns amalgamated free products of von Neumann algebras. Under the hypotheses of Theorem~\ref{thm:main}, let $N$ be another tracial von Neumann algebra and let $b\in N$ be a Haar unitary. Writing $w:=W(a_1,\ldots,a_n)$, we have $M\ast_{w=b}N\cong M\ast N$, where the amalgamation is with respect to the trace-preserving isomorphism between $W^\ast(w)$ and $W^\ast(b)$ taking $w$ to $b$. Indeed, by Theorem~\ref{thm:main} we have $M=W^\ast(w)\ast B$ for some $B\cong M$, and hence, by Lemma~\ref{lem:free-product-identities}(2) with $v=1$, we obtain $M\ast_{w=b}N\cong B\ast N\cong M\ast N$.

Similarly, by Corollary~\ref{cor:cyclic}, if $u\in F_r$, $r\geq 2$, is a nontrivial word which is not a proper power and $h$ is an element of infinite order in a countable group $H$, then $L(F_r\ast_{u=h}H)\cong L(F_{r-1})\ast L(H)$.

This also follows from the more recent free complementation results of Shlyakhtenko \cite[Proposition~7.1]{ShlyakhtenkoSemicircular} and generalises his earlier results on amalgamations over cyclic subgroups generated by products of commutators \cite{ShlyakhtenkoFuchsian}, which in particular settle the case of closed orientable surface groups in the problem of de la Harpe and Voiculescu \cite{HarpeVoiculescu}.

In the case of cyclic amalgamations of two free groups, we obtain a complete characterisation of when the resulting von Neumann algebra is a free group factor. This answers a special case of a question mentioned by Dykema and Ricard in \cite[Section 0.3]{AIMFreeAnalysis} on when an amalgamated free product of two free group factors is again a free group factor.

\begin{corollary}\label{cor:amalgamations}
Let $r,s\geq 2$, let $u\in F_r$ and $v\in F_s$ be nontrivial words which are not proper powers, and let $k,l\geq 1$. Put $\Gamma:=F_r\ast_{u^k=v^l}F_s$. Then
$$
    L(\Gamma)\cong L(F_{r-1})
    \ast L(\langle x,y\mid x^k=y^l\rangle)
    \ast L(F_{s-1}).
$$
Furthermore, $L(\Gamma)$ is isomorphic to a free group factor if and only if either $\min(k,l)=1$ or $k=l=2$, in which case $L(\Gamma)\cong L(F_{r+s-1})$.
\end{corollary}

\begin{proof}
By Corollary~\ref{cor:cyclic}, there exist free product decompositions $L(F_r)=B_u\ast W^\ast(u)$ and $L(F_s)=W^\ast(v)\ast B_v$, where $B_u\cong L(F_{r-1})$ and $B_v\cong L(F_{s-1})$. Consequently,
$$
    L(\Gamma)\cong B_u
    \ast\big(W^\ast(u)\ast_{u^k=v^l}W^\ast(v)\big)
    \ast B_v.
$$
The amalgamated free product in the middle is the group von Neumann algebra of $G_{k,l}:=\langle x,y\mid x^k=y^l\rangle$, which establishes the first assertion.

The element $z:=x^k=y^l$ generates an infinite cyclic central subgroup of $G_{k,l}$, and $G_{k,l}/\langle z\rangle\cong \ZZ/k\ast\ZZ/l$. Thus $G_{k,l}$ is amenable if and only if $\min(k,l)=1$ or $k=l=2$.

If $G_{k,l}$ is amenable, then $L(G_{k,l})\ast L(\ZZ)\cong L(F_2)$ by \cite[Corollary 5.3]{DykemaFreeProducts}. As $B_u$ and $B_v$ together contribute $r+s-2$ free copies of $L(\ZZ)$, we obtain $L(\Gamma)\cong L(F_{r+s-1})$.

Otherwise, the relative commutant of the diffuse subalgebra $L(\langle z\rangle)$ in $L(\Gamma)$ contains the nonamenable algebra $L(G_{k,l})$ with a trace-preserving conditional expectation. By Ozawa's solidity theorem \cite{OzawaSolid}, $L(\Gamma)$ cannot be isomorphic to a free group factor.
\end{proof}

In particular, Corollary~\ref{cor:amalgamations} gives a classification of the von Neumann algebras of doubles of free groups according to whether they are free group factors. Namely, if $w\in F_n$, $n\geq 2$, is a nontrivial word, then $L(F_n\ast_{w=w}F_n)\cong L(F_{2n-1})$ if $w$ is not a proper power or is the square of a word which is not a proper power. In all other cases the von Neumann algebra of the double is not a free group factor.

The constructions of the derivations in the two settings are substantially different. In the group-theoretic setting we work with regular cocycles and solve systems of linear equations over group rings. Theorem~\ref{thm:direct-flow} shows that, on an arbitrary finitely generated group, a weighted square-summability condition on a regular cocycle suffices to integrate the associated derivation. In the semicircular setting we work with liberation derivations and free difference quotients, using the Fock space representation. The subsequent passage from derivations to automorphisms and from automorphisms to isomorphisms is largely common to both settings.

Our integration argument combines Nelson's commutator theorem with the spatial derivation theorem of Bratteli and Robinson (Proposition~\ref{prop:integration-criterion}). The construction of small cocycles uses the strong Atiyah theorem for locally indicable groups \cite{JaikinLopezAlvarez} and Shlyakhtenko's long-word lemma \cite[Lemma~4.3]{ShlyakhtenkoSemicircular}. An outline of the proofs is given in Section~2.

\begin{remark}
This paper grew out of the ``OpenAI'' seminar held at Leipzig University in the winter semester 2026/27, in which we studied several of the mathematical papers released by OpenAI, including~\emph{An isomorphism of the free group factors} \cite{OpenAI}. 

Initial versions of the proofs were obtained with extensive use of ChatGPT, in particular GPT-6.2 with extra-high reasoning effort in Chat mode, as well as GPT-6.2 Astra Max and Ultra in Work mode. An AI-generated proof draft for the free complementation of $X^2Y^3$ was available on December 5, 2026, and for words of the form $X^pY^q$ by December 9. By December 10, proof drafts were available for free complementation of arbitrary non-power words in free group factors and for the isomorphism theorem for limit groups. 

A manuscript entitled \emph{Free complements of words in tracial free products}, containing Theorem~\ref{thm:main} and Corollaries~\ref{cor:cyclic} and~\ref{cor:amalgamations} of the present paper, was submitted to arXiv on December 13 (submission identifier \texttt{submit/8523722}), but the submission was cancelled on December 14 in order to incorporate further results. Thus these results were obtained independently of the second version of \cite{ShlyakhtenkoSemicircular}.
\end{remark}

\section{Outline of the proof}

\subsection{Integrating derivations}

In Proposition~\ref{prop:integration-criterion} we give a general criterion for integrating derivations to one-parameter groups of trace-preserving automorphisms. The proof combines Nelson's commutator theorem with a result of Bratteli and Robinson on integration of derivations. The criterion requires estimates on the derivation and its commutator with a suitable positive self-adjoint operator on the underlying Hilbert space.

In the group-theoretic setting, let $H$ be a finitely generated group and let $c$ be a Haar unitary free from $L(H)$. Our starting point is a regular cocycle, i.e., a map $b\colon H\to\ell^2(H;\RR)$ satisfying $b(gh)=b(g)+gb(h)$. Given such a cocycle and a centered self-adjoint element $s\in W^\ast(c)$, we consider the differential equations
$$
    \frac{d}{dt}\theta_t(g)
    =i\theta_t\left(\sum_{h\in H}b(g)_h hsh^{-1}\right)\theta_t(g),
    \qquad g\in H,
$$
with initial conditions $\theta_0(g)=g$ and with $\theta_t(c)=c$.

In Theorem~\ref{thm:direct-flow} we establish that if the values of $b$ on a finite generating set $S$ of $H$ satisfy
$$\eq{eq-decay}
    \sum_{h\in H}(1+|h|)^2|b(X)_h|^2<\infty
$$
for every $X\in S$, then these equations give rise to a one-parameter group of trace-preserving automorphisms of $L(H\ast\langle c\rangle)$.

The main estimate in the proof is obtained by considering the effect of the derivation on the reduced words in $H\ast\langle c\rangle$, counting only the letters from $H$. In the semicircular setting we apply the same integration criterion, using instead the number operator in the Fock space representation.

Throughout the paper, we denote the operator norm by $\|\cdot\|$ and the tracial norm by $\|\cdot\|_2$.

Taking $s:=\arg(c)$ in Corollaries~\ref{cor:flow-word} and~\ref{cor:flow-conjugators}, we obtain the following relation between properties of the cocycle $b$ and properties of the resulting automorphisms:
\begin{itemize}
    \item If $b(g)=\delta_1$, then $\theta_1(g)=cg$. More generally, $\|\theta_1(g)-cg\|\leq 3\pi\|b(g)-\delta_1\|_2$.
    \item If $b(g)=0$, then $\theta_1(g)=g$. More generally, $\|\theta_1(g)-g\|\leq 3\pi\|b(g)\|_2$.
    \item If the restriction of $b$ to a subgroup $B\leq H$ is inner, given by $b(g)=(1-g)q$ for some $q\in\ell^2(H;\RR)$, then the restriction of $\theta_1$ to $L(B)$ is given by $\theta_1(x)=vxv^\ast$ for some unitary $v$ satisfying $\|v-1\|\leq 3\pi\|q\|_2$.
\end{itemize}

Let $\Pi\colon H\ast\langle c\rangle\to H$ be the natural homomorphism sending $c$ to $1$. We will also use the following properties.
\begin{itemize}
    \item The automorphisms $\theta_t$ preserve the grading associated with $\Pi$, i.e., $\theta_t(\ell^2(\Pi^{-1}(g)))=\ell^2(\Pi^{-1}(g))$ for every $g\in H$, where we also denote the $L^2$-extension of $\theta_t$ by $\theta_t$.
    \item In particular, for every subgroup $G\leq H$, the automorphisms $\theta_t$ restrict to automorphisms of $L(\Pi^{-1}(G))$.
    \item If $b$ is inner on a subgroup $B\leq H$, then the unitary implementing the restriction of $\theta_1$ to $L(B)$ can be chosen in $L(\ker\Pi)$.
\end{itemize}

\subsection{Constructing derivations with prescribed properties}

Prescribing values of a cocycle, or requiring it to be inner on certain subgroups, amounts to solving linear equations over the group ring. When the corresponding matrix $R$ is surjective, its canonical right inverse $R^\ast(RR^\ast)^{-1}$ and the projection onto its kernel can be approximated exponentially well by matrices over the group ring. By Lemma~\ref{lem:decaying-solutions}, this allows us to construct solutions satisfying the decay condition~\eqref{eq-decay}.

In Section~5.B we specialise to a class of groups which includes iterated extensions of cyclic centralizers. Every limit group $G$ embeds into such an extension of a finitely generated free group $F$ \cite[Theorem~1.15]{WiltonHall}. Thus we may assume that $G$ is a subgroup of a group $H=H_m$, where $H_0:=F$ and $H_j:=H_{j-1}\ast_{\langle r_j\rangle} A_j$ for $j=1,\ldots,m$, where $r_j\neq 1$, $C_{H_{j-1}}(r_j)=\langle r_j\rangle$ and $A_j=\langle r_j\rangle\times\ZZ^{d_j}$ with $1\leq d_j<\infty$.

We construct cocycles on $H$ by prescribing their values on the free generators of $F$ and requiring their restrictions to the groups $A_j$ to be inner. We need two types of cocycles.

\pnplain To remove an amalgamation relation, we want an automorphism taking the amalgamating element $r$ to $cr$. Thus we need to construct a cocycle satisfying $b(r)=\delta_1$. For free complementation we need a similar construction, with the additional requirement that the cocycle be inner on each of the cyclic subgroups generated by the free generators.

\pnplain To prove free absorption, we want an automorphism which moves the generators of $G$ arbitrarily little, but takes some element $l\in G$ close to $cl$. Thus we seek a cocycle whose values on a prescribed finite subset are small, but whose value at $l$ is close to $\delta_1$. For relative free absorption, given abelian subgroups $A,B_1,\ldots,B_k$ of $G$, we additionally require that the cocycle vanish on $A$ and be inner on each $B_j$, with small implementing vectors.

The first construction is carried out in Section~5.B and the second in Section~5.C.

In the semicircular setting, let $X_1,X_2$ be free standard semicircular elements, put $P:=W^\ast(X_1,X_2)$ and let $S$ be a standard semicircular element free from $P$. Given $Z=a_1X_1+a_2X_2$ as in Theorem~\ref{thm:free_complement}, we want to construct a derivation satisfying
$$
    D(Z)=S,\qquad D(S)=-Z.
$$
The corresponding one-parameter group of automorphisms then satisfies $\theta_t(Z)=(\cos t)Z+(\sin t)S$ and, in particular, $\theta_{\pi/2}(Z)=S$.

As in the group-theoretic setting, we also need automorphisms which fix $Z$ and move $X_1,X_2$ arbitrarily little, while taking some element of $P$ close to $S$. In both constructions we require that the restrictions of the automorphisms to $W^\ast(X_i)$ be given by unitary conjugation, with the implementing unitaries close to $1$ in the second construction. Here it suffices to work with the tracial norm.

These constructions are carried out in Section~9 using liberation derivations and free difference quotients.

\subsection{From automorphisms to isomorphisms}

Let us briefly explain how the above constructions lead to the main theorems. We will repeatedly use the following two well-known facts about tracial free products.

\begin{lemma}\label{lem:free-product-identities}
\pn If $c$ is a Haar unitary free from a tracial von Neumann algebra $M$ and $u\in\mathcal U(M)$, then $cu$ is a Haar unitary free from $M$ and $M\ast W^\ast(c)=M\ast W^\ast(cu)$. In particular, $c\mapsto cu$ extends to a trace-preserving automorphism of this free product fixing $M$ pointwise.

\pn Let $B$ and $D$ be tracial von Neumann algebras with a common von Neumann subalgebra $A$, on which their traces agree. Suppose that $B=R\ast vAv^\ast$, where $R\subseteq B$ is a von Neumann subalgebra and $v\in B$ is a unitary. Then in the amalgamated free product $B\ast_A D$ we have $B\ast_A D=R\ast vDv^\ast$.
\end{lemma}

\begin{proof}
\pnplain In an alternating word in nonzero powers of $cu$ and centered elements of $M$, expand $cu$ and $(cu)^\ast=u^\ast c^\ast$. Whenever the sign of the power of $c$ changes, the intervening coefficient from $M$ is centered (possibly conjugated by $u$). Expanding the other coefficients into scalar and centered parts thus gives reduced words involving nonzero powers of $c$, all of trace zero. The same argument applies to a nonzero power of $cu$. This proves that $cu$ is Haar and free from $M$. The equality of the generated algebras follows from $c=(cu)u^\ast$.

\pnplain Write $B=v^\ast Rv\ast A$. By the defining freeness relations for the amalgamated free product, $(v^\ast Rv\ast A)\ast_A D=v^\ast Rv\ast D$. Conjugating this decomposition by $v$ gives the assertion.
\end{proof}

\medskip
\noindent\textbf{Free absorption.}

Suppose first that we have constructed a cocycle $b$ on $G$ whose values on a finite generating set of $G$ are small and whose value at some element $l\in G$ is close to $\delta_1$.

The corresponding automorphism $\theta_1$ of $L(G)\ast W^\ast(c)$ moves the generators of $G$ only slightly, while $\theta_1(l)$ is close to $cl$. By Lemma~\ref{lem:free-product-identities}(1) we may postcompose with the automorphism fixing $L(G)$ pointwise and sending $c$ to $cl^{-1}$, thus bringing $c$ close to the image of $L(G)$.

In the actual construction, the cocycle is defined on a larger group $H$. Preservation of the grading allows us to restrict the resulting automorphisms to the appropriate subalgebra. More precisely, for the natural epimorphism $\Pi\colon H\ast F_\infty\to H$ sending the additional free generators to $1$, the group $\Pi^{-1}(G)$ is a free product of $G$ and a free group of infinite rank.

We can therefore carry out the above procedure for each of the additional free generators of $\Pi^{-1}(G)$. The passage from these automorphisms to an isomorphism is provided by Lemma~\ref{lem:successive-approximation}.

The proof of Theorem~\ref{thm:limit-group-absorption} in Section~6 consists in verifying the hypotheses of this lemma using Corollary~\ref{prop:small-limit-cocycles}.

In the semicircular setting, we apply the same successive approximation lemma in its tracial-norm version (Remark~\ref{rem:successive-approximation}). The automorphisms constructed in Proposition~\ref{prop:rotate} yield an isomorphism $\Phi\colon P\to P\ast W^\ast(S)$ fixing $Z$ and taking each $W^\ast(X_i)$ to a unitary conjugate of itself.

\medskip
\noindent\textbf{Removing relations.}

Consider a single step in the construction of the ambient group $H$, i.e., an amalgamated free product $D\ast_{\langle r\rangle}A$ as above.

Using a cocycle on $D$ satisfying $b(r)=\delta_1$, we obtain an automorphism $\beta$ of $L(D\ast\langle c\rangle)$ satisfying $\beta(r)=cr$.

By Lemma~\ref{lem:free-product-identities}(1), applying $\beta^{-1}$ to the decomposition with free generator $cr$ gives
$$
    L(D\ast\langle c\rangle)=\beta^{-1}(L(D))\ast L(\langle r\rangle).
$$
Taking the amalgamated free product with $L(A)$ over $L(\langle r\rangle)$ and using Lemma~\ref{lem:free-product-identities}(2), we obtain an isomorphism $L(D\ast A)\cong L((D\ast_{\langle r\rangle}A)\ast\langle c\rangle)$. In this way we remove the amalgamation relation at the expense of adjoining an additional free generator.

The above isomorphism preserves the gradings associated with the natural epimorphisms onto $D\ast_{\langle r\rangle}A$. Iterating the construction and adjoining countably many further free generators, we obtain a grading-preserving isomorphism
$$
    L(\Gamma)\cong L(H\ast F_\infty),
    \qquad
    \Gamma:=F\ast A_1\ast\ldots\ast A_m\ast F_\infty,
$$
where the gradings are associated with the natural epimorphisms $\Lambda\colon\Gamma\to H$ and $\Pi\colon H\ast F_\infty\to H$.

Restricting to the homogeneous subspaces corresponding to elements of $G$, we obtain $L(\Lambda^{-1}(G))\cong L(\Pi^{-1}(G))$. By the Kurosh subgroup theorem, the algebra on the left is isomorphic to $L(F_\infty)$, whereas the algebra on the right is isomorphic to $L(G)\ast L(F_\infty)$. Together with Theorem~\ref{thm:limit-group-absorption}, this yields Theorem~\ref{thm:limit-groups}.

\medskip
\noindent\textbf{Free complementation.}

In the proofs of both Theorem~\ref{thm:main} and Theorem~\ref{thm:free_complement}, we first work in the free product $P=A_1\ast\ldots\ast A_n$, where $A_i$ is the von Neumann algebra generated by the Haar unitary $a_i$ or the semicircular element $X_i$, respectively.

Given a subalgebra $B\subseteq P$ for which we want to construct a free complement, it suffices to find algebras $P\subseteq N'\subseteq N$ and isomorphisms $T\colon P\to N$ and $T'\colon P\to N'$ taking each $A_i$ to a unitary conjugate of itself, and such that $N=T(B)\ast N'$. Indeed, we can then pull this free product decomposition back to $P$ and enlarge the subalgebras $A_i$ to the original summands $M_i$ by Lemma~\ref{lem:free-product-identities}(2). This observation is formulated in Proposition~\ref{prop:free-complementation-criterion}.

In the setting of Theorem~\ref{thm:main}, put $w:=W(a_1,\ldots,a_n)$ and $B:=W^\ast(w)$. We use relative absorption twice, first for the whole family of additional free generators $c_1,c_2,\ldots$ and then for the tail starting at $c_2$. The first isomorphism followed by the exact displacement gives an isomorphism $T\colon P\to N:=P\ast W^\ast(c_1,c_2,\ldots)$ taking $w$ to $c_1w$. By Lemma~\ref{lem:free-product-identities}(1), the algebra $N':=P\ast W^\ast(c_2,c_3,\ldots)$ is a free complement of $W^\ast(c_1w)$, and the second absorption isomorphism gives the required map $T'\colon P\to N'$.

In the semicircular setting the argument is similar, but we need only one additional semicircular element $S$. We compose the absorption isomorphism $\Phi\colon P\to P\ast W^\ast(S)$ fixing $Z$ with the automorphism $\beta$ taking $Z$ to $S$. The resulting isomorphism $T:=\beta\circ\Phi$ takes $W^\ast(Z)$ to $W^\ast(S)$, which has $P$ itself as a free complement. Thus we can take $N'=P$ and $T'=\operatorname{id}_P$.

\section{Cocycles and derivations}

\subsection{Cocycles}

Let us recall some basic facts about cocycles and Fox derivatives. For more background, see \cite[Sections II.5 and IV.2]{Brown}.

Let $G$ be a countable group acting linearly on a real or complex vector space $V$. A map $b\colon G\to V$ is called a \emph{cocycle} for this action if it satisfies the cocycle identity $b(gh)=b(g)+gb(h)$ for all $g,h\in G$. It follows that $b(1)=0$ and $b(g^{-1})=-g^{-1}b(g)$. In the particular case where $V=\ell^2(G;\RR)$ and $G$ acts by left multiplication, we call $b$ a \emph{real regular cocycle}.

For every $q\in V$, the map $b(g):=(1-g)q$ is a cocycle. Cocycles of this form are called \emph{inner}.

In the case of a free group $F$ with a free generating set $S$, the values of a cocycle can be prescribed arbitrarily on $S$ and determine the cocycle uniquely: expanding a word using the cocycle identity and the formula for inverses is unaffected by cancellation of adjacent inverse letters.

The coefficients occurring in this expansion are the Fox derivatives. For $X\in S$, the Fox derivative $\partial_X\colon F\to\ZZ[F]$ is the cocycle determined by $\partial_X(X)=1$ and $\partial_X(Y)=0$ for $Y\in S\setminus\{X\}$. More explicitly, writing $W=S_1\ldots S_m$ as a reduced word and putting $P_j:=S_1\ldots S_j$, with $P_0:=1$, we have
$$
    \partial_X(W)=\sum_{S_j=X}P_{j-1}-\sum_{S_j=X^{-1}}P_j.
$$
Thus for every cocycle $b\colon F\to V$,
$$\eq{eq:cocycle-fox}
    b(W)=\sum_{X\in S}\partial_X(W)b(X),
$$
where the action of $F$ is extended linearly to its group ring. In what follows we will mostly work directly with the cocycle identity, but the group-ring rows used to express cocycle values are precisely these Fox derivatives, composed with the chosen parametrization of the generator values.

\subsection{Deformations arising from cocycles}

Let $G$ be a group, let $\cal A$ be a unital $C^\ast$-algebra and let $\al$ be a unitary representation of $G$ in $\cal A$. We also denote its linear extension to $\CC[G]$ by $\al$. For $g\in G$ and $h\in\cal A$ we put $g\cdotc h:=\al(g)h\al(g)^\ast$ and extend this action linearly to $\CC[G]$. Note that $(PQ)\cdotc h=P\cdotc(Q\cdotc h)$ for $P,Q\in\CC[G]$, and that the action of $\RR[G]$ preserves self-adjointness.

Recall that, given two unital $\ast$-algebras $\cal B$ and $\cal A$ and a $\ast$-homomorphism $\varphi\colon\cal B\to\cal A$, a derivation with respect to $\varphi$ is a linear map $D\colon\cal B\to\cal A$ satisfying the Leibniz rule $D(xy)=D(x)\varphi(y)+\varphi(x)D(y)$. If additionally $D(x^\ast)=D(x)^\ast$ for every $x\in\cal B$, we call $D$ a $\ast$-derivation.

If $\cal B$ is a $\ast$-subalgebra of $\cal A$ and $\phi$ is the inclusion, we speak of a derivation on $\cal B$ with values in $\cal A$. When additionally $\cal B=\cal A$, we simply speak of a derivation on $\cal A$.

We now consider derivations $D\colon\CC[G]\to\cal A$ with respect to $\al$.

There is a natural correspondence between such derivations and cocycles for the conjugation action of $G$ on $\cal A$ (cf.~\cite[Chapter X]{CartanEilenberg}). Indeed, given a derivation $D$, putting $d(g):=D(g)\al(g)^\ast$, the Leibniz rule gives $d(gh)=d(g)+g\cdotc d(h)$. Thus $d$ is a cocycle for the conjugation action of $G$ on $\cal A$. Conversely, given such a cocycle $d$, the formula $D(g):=d(g)\al(g)$ defines, by linear extension, a derivation.

Moreover, the identity $D(g^{-1})=-\al(g)^\ast D(g)\al(g)^\ast$ implies that $D$ is a $\ast$-derivation if and only if $d(g)$ is skew-adjoint for every $g\in G$.

In particular, given a real regular cocycle $b\colon G\to\RR[G]$ and a self-adjoint element $s\in\cal A$, the map $d(g):=i(b(g)\cdotc s)$ is a skew-adjoint-valued cocycle for the conjugation action. We thus obtain a $\ast$-derivation given by $D(g):=i(b(g)\cdotc s)\al(g)$.

Suppose that $(\theta_t)_{t\in\RR}$ is a one-parameter group of $\ast$-automorphisms of $\cal A$ such that $t\mapsto\theta_t(\al(g))$ is differentiable for every $g\in G$. Differentiating at $t=0$ gives a $\ast$-derivation $D$ with respect to $\al$.

Conversely, given a $\ast$-derivation $D$ with respect to $\al$, we may ask whether it arises in this way. By the group property, the automorphisms would necessarily satisfy $\frac{d}{dt}\theta_t(\al(g))=\theta_t(D(g))$. For the derivation arising from a regular cocycle $b$ as above, this becomes
$$
    \frac{d}{dt}\theta_t(\al(g))
    =i\theta_t(b(g)\cdotc s)\theta_t(\al(g)).
$$

In Section~\ref{sec:flows}, we will consider the case where $\cal A=L(G)\ast W^\ast(c)$, with $c$ a Haar unitary, $s\in W^\ast(c)$ centered and self-adjoint, and $\al$ the canonical inclusion of $G$ into $\cal A$.

For group-ring-valued cocycles, the corresponding derivation extends to a $\ast$-derivation on the algebra generated algebraically by $\CC[G]$ and $W^\ast(c)$ which vanishes on $W^\ast(c)$ and preserves this algebra.

In our applications we will also need cocycles with values in $\ell^2(G;\RR)$. We will see that freeness allows us to extend the conjugation action on $s$ to $\ell^2(G)$. The main issue is then to integrate a derivation which need not preserve its original domain.

In the next section we first establish a general criterion for integrating derivations to one-parameter groups of automorphisms and then apply it to derivations arising from regular cocycles.

\section{Integration of derivations}\label{sec:flows}

\subsection{A general integration criterion}

The integration of derivations to one-parameter groups of automorphisms has a long history in mathematical physics; see in particular \cite{BRTrace,BratteliRobinson}. In the context of free probability, closely related constructions occur in \cite{VoiculescuCyclomorphy,ShlyakhtenkoEntropy,DabrowskiIoana}, and more recently in \cite{OpenAI,ShlyakhtenkoSemicircular}.

We begin with a general criterion for integrating derivations to one-parameter groups of automorphisms, combining Nelson's commutator theorem with a theorem of Bratteli and Robinson on spatial derivations. We will apply it both to derivations arising from regular cocycles and to derivations arising from free difference quotients.

\begin{proposition}\label{prop:integration-criterion}
Let $M$ be a tracial von Neumann algebra, let $\cal A\subseteq M$ be a weakly dense unital $\ast$-subalgebra, and let $D\colon\cal A\to M$ be a $\ast$-derivation satisfying $\tau(Dx)=0$ for every $x\in\cal A$.

Suppose that $N\geq 1$ is a self-adjoint operator on $L^2(M)$ such that $\cal A$ is invariant under $N$ and is a core for $N^{3/2}$. Suppose furthermore that for some $C>0$ and all $x,y\in\cal A$ we have
$$\eq{eq:integration-criterion}
    |\langle Dx,y\rangle|
    +|\langle DNx,y\rangle-\langle Dx,Ny\rangle|
    \leq C\|N^{1/2}x\|_2\|N^{1/2}y\|_2.
$$
Then $D$ is essentially skew-adjoint on $\cal A$, and there exists a unique strongly continuous one-parameter group of trace-preserving automorphisms $\theta_t$ of $M$ whose extensions to $L^2(M)$ are given by $e^{t\overline D}$.

For every $x\in\cal A$ we have
$$\eq{eq:general-displacement}
    \|\theta_t(x)-x\|\leq |t|\|Dx\|.
$$
Moreover, if $Dx$ belongs to the operator-norm closure of $\cal A$, then
$$
    \frac{d}{dt}\theta_t(x)=\theta_t(Dx),
$$
where the derivative is taken in the operator norm.
\end{proposition}

\begin{proof}
Since $D$ is a $\ast$-derivation and $\tau\circ D=0$, the Leibniz rule gives
$$
    \langle Dx,y\rangle+\langle x,Dy\rangle
    =\tau(D(y^\ast x))=0.
$$
Thus $D$ is skew-symmetric.

By \eqref{eq:integration-criterion}, the symmetric form $a(x,y):=\langle-iDx,y\rangle$ extends continuously to $\operatorname{Dom}(N^{1/2})$, and the corresponding commutator estimate extends to $\operatorname{Dom}(N^{3/2})$. Consequently, by Nelson's commutator theorem \cite[Theorem X.36$'$, p.~193]{ReedSimonII}, the operator associated with $a$ is essentially self-adjoint on $\cal A$. Since this operator agrees with $-iD$ on $\cal A$, it follows that $K:=-i\overline D$ is self-adjoint.

We represent $M$ on $L^2(M)$ by left multiplication, denoting the corresponding operators by $L_x$, $x\in M$. By the Leibniz rule, for every $x\in\cal A$ we have $i[K,L_x]=L_{Dx}$ on $\cal A$. Since $\cal A$ is a core for $K$ and both $L_x$ and $L_{Dx}$ are bounded, approximation in the graph norm shows that $L_x$ preserves $\operatorname{Dom}(K)$ and the above identity holds on $\operatorname{Dom}(K)$.

Thus the spatial derivation implemented by $K$ is defined on $\cal A$. Since the cyclic trace vector $\Omega:=1$ satisfies $K\Omega=0$ and $\cal A\Omega$ is a core for $K$, we may apply \cite[Theorem 1]{BRTrace} (see also \cite[Theorem 3.2.61]{BratteliRobinson}) to conclude that $e^{itK}Me^{-itK}=M$.

Hence $\theta_t:=\operatorname{Ad}(e^{itK})|_M$ defines a one-parameter group of automorphisms of $M$. Since $e^{itK}\Omega=\Omega$, these automorphisms preserve the trace and their extensions to $L^2(M)$ coincide with $e^{itK}=e^{t\overline D}$.

For $x\in\cal A$, integration in $L^2(M)$ gives
$$
    \theta_t(x)-x=\int_0^t\theta_r(Dx)\,dr.
$$
Since the integrand is bounded in operator norm by $\|Dx\|$, we obtain \eqref{eq:general-displacement}. In particular, $t\mapsto\theta_t(x)$ is continuous in the operator norm for every $x$ in the operator-norm closure of $\cal A$. If $Dx$ belongs to this closure, then the integral above converges in the operator norm and differentiation gives the final assertion.
\end{proof}

The following consequence of Proposition~\ref{prop:integration-criterion} will be useful in the semicircular setting.

\begin{corollary}\label{cor:integration-degree-estimate}
Let $M$, $\cal A$ and $D$ be as in the first paragraph of Proposition~\ref{prop:integration-criterion}. Suppose that $L^2(M)=\bigoplus_{n\geq 0}H_n$ is an orthogonal decomposition such that $\cal A$ is the algebraic direct sum of the spaces $H_n$.

Let $Q_n$ denote the orthogonal projection onto $H_n$. If there exist $C,c>0$ such that
$$
    \|Q_mDQ_n\|_{2\to 2}
    \leq C\sqrt{(m+1)(n+1)}e^{-c|m-n|}
$$
for all $m,n\geq 0$, then the conclusions of Proposition~\ref{prop:integration-criterion} hold.
\end{corollary}

\begin{proof}
Let $N$ be the self-adjoint operator acting on $H_n$ by multiplication by $n+1$. Clearly $\cal A$ is invariant under $N$ and is a core for every positive power of $N$.

By the assumed estimate, the left-hand side of \eqref{eq:integration-criterion} is bounded above by
$$
    C\sum_{m,n\geq 0}(1+|m-n|)e^{-c|m-n|}
    \|N^{1/2}Q_nx\|_2\|N^{1/2}Q_my\|_2.
$$
Grouping the terms according to $m-n$ and applying the Cauchy--Schwarz inequality yields \eqref{eq:integration-criterion}.
\end{proof}

\subsection{Integration of regular cocycles}

Let $H$ be a finitely generated group with word length $|\cdot|$ associated with a finite symmetric generating set $S$. Put $\widetilde H:=H\ast\langle c\rangle$, where $c$ generates an infinite cyclic group, and let $\Pi\colon\widetilde H\to H$ be the natural epimorphism sending $c$ to $1$.

We identify group elements with their canonical unitaries in $M:=L(\widetilde H)$ and consider the conjugation action of $H$ on $M$ as in Section~3.B.

Fix a centered self-adjoint element $s\in W^\ast(c)$. We first show that the map $\xi\mapsto\xi\cdotc s$ extends from the group ring to $\ell^2(H)$.

Recall that for a finite family of centered free elements $x_1,\ldots,x_m$ of a tracial von Neumann algebra, we have Voiculescu's inequality (see \cite[Theorem 3.3]{CadilhacRicard}):
$$\eq{eq:free-khintchine}
    \left\|\sum_{j=1}^m x_j\right\|
    \leq 2\left(\sum_{j=1}^m\|x_j\|_2^2\right)^{1/2}
    +\max_{1\leq j\leq m}\|x_j\|.
$$

\begin{lemma}\label{lem:conjugation-norm}
For every $\xi\in\ell^2(H)$, the sum $\xi\cdotc s:=\sum_{h\in H}\xi_h hsh^\ast$ converges in the operator norm and satisfies
$$\eq{eq:conjugation-norm}
    \|\xi\cdotc s\|\leq 3\|s\|\|\xi\|_2.
$$
\end{lemma}

\begin{proof}
The unitaries $hch^\ast$, $h\in H$, form a free family of Haar unitaries. Consequently, the elements $hsh^\ast$, $h\in H$, are centered and free.

Applying \eqref{eq:free-khintchine}, for $\xi\in\CC[H]$ we obtain
$$
    \|\xi\cdotc s\|
    \leq 2\|\xi\|_2\|s\|_2+\max_{h\in H}|\xi_h|\|s\|
    \leq 3\|\xi\|_2\|s\|.
$$
The result follows by density of $\CC[H]$ in $\ell^2(H)$.
\end{proof}

We now state the integration theorem for regular cocycles.

\begin{theorem}\label{thm:direct-flow}
Let $b\colon H\to\ell^2(H;\RR)$ be a real regular cocycle satisfying
$$\eq{eq:weighted-cocycle}
    \sum_{h\in H}(1+|h|)^2|b(X)_h|^2<\infty
    \qquad (X\in S).
$$
Then there exists a unique one-parameter group of trace-preserving automorphisms $\theta_t$ of $M$ fixing $c$ and satisfying
$$\eq{eq:limit-flow}
    \frac{d}{dt}\theta_t(g)
    =i\theta_t(b(g)\cdotc s)\theta_t(g),
    \qquad g\in H,
$$
where the derivative is taken in the operator norm.

Moreover, the automorphisms $\theta_t$ preserve the grading associated with $\Pi$, i.e., their extensions to $L^2(M)$ satisfy
$$\eq{eq:grading-preservation}
    \theta_t\big(\ell^2(\Pi^{-1}(g))\big)=\ell^2(\Pi^{-1}(g))
    \qquad (g\in H,\ t\in\RR).
$$
\end{theorem}

Note that condition \eqref{eq:weighted-cocycle} is independent of the choice of finite generating set. In particular, it is satisfied if the values of $b$ on the generators have exponentially decaying $\ell^2$-tails.

Our main observation here is that the weighted square-summability condition \eqref{eq:weighted-cocycle} suffices to establish the hypotheses of Proposition~\ref{prop:integration-criterion}. This allows us to work with groups with relations and arbitrary centered bounded self-adjoint elements $s\in W^\ast(c)$, without assuming that the cocycle can be approximated by group-ring-valued cocycles.

The passage beyond group-ring-valued cocycles is particularly important for groups with one end. By the classical connection between ends and group cohomology due to Specker, every cocycle of a finitely generated one-ended group $H$ with values in $\RR[H]$ is inner (cf.~\cite[Remark~3.5 in the arXiv version]{DabrowskiIoana}). Indeed, for such a cocycle $b$, the function $\xi(h):=b(h)_h$ satisfies $b(g)_h=\xi(h)-\xi(g^{-1}h)$. Since $b(X)$ is finitely supported for every generator $X$, the function $\xi$ is constant outside a finite set, by one-endedness of the Cayley graph. Subtracting this constant gives a potential in $\RR[H]$.

If $H$ is moreover nonamenable, the spectral gap of the regular representation implies that the map $q\mapsto((1-X)q)_{X\in S}$ is bounded below. Hence the space of inner regular cocycles is closed for $\ell^2$-convergence on the generators. In particular, a regular cocycle with $b(r)=\delta_1$ for an element $r$ of infinite order cannot be approximated in this sense by group-ring-valued cocycles of such a group, since $\|b(r^n)\|_2=\sqrt n$ for $n\geq 1$. Cocycles with this prescribed value will play a central role in Section~5.

We now begin the proof of Theorem~\ref{thm:direct-flow}.

By Lemma~\ref{lem:conjugation-norm}, the identity $(g\xi)\cdotc s=g(\xi\cdotc s)g^\ast$ continues to hold for every $g\in H$ and $\xi\in\ell^2(H)$.

Consequently, by the discussion in Section~3.B, the real regular cocycle $b$ gives rise to a $\ast$-derivation $D\colon\CC[H]\to M$, which extends uniquely to a $\ast$-derivation $D\colon\CC[\widetilde H]\to M$ satisfying
$$\eq{eq:regular-derivation}
    D(g)=i(b(g)\cdotc s)g,\qquad D(c)=0.
$$

We regard $D$ as a densely defined operator on $L^2(M)$ with domain $\cal A:=\CC[\widetilde H]$.

\begin{lemma}\label{lem:skew-symmetry}
We have $\tau(Dx)=0$ for every $x\in\cal A$. In particular, $D$ is skew-symmetric.
\end{lemma}

\begin{proof}
We first show that $\tau(Dx)=0$ for every $x\in\cal A$.

By the Leibniz rule and Lemma~\ref{lem:conjugation-norm}, for every $w\in\widetilde H$ the element $(Dw)w^\ast$ is an operator norm limit of linear combinations of conjugates of $s$ by elements of $\widetilde H$. Since $s\in W^\ast(c)$, it follows that $\tau(Dw)=0$ unless $w$ is conjugate to a power of $c$.

On the other hand, if $w=vc^kv^\ast$, then $Dw=[(Dv)v^\ast,w]$, and hence $\tau(Dw)=0$ also in this case.

Consequently, for every $x,y\in\cal A$ we have $\langle Dx,y\rangle+\langle x,Dy\rangle =\tau(D(y^\ast x))=0$, as required.
\end{proof}

\subsection{Proof of the integration theorem}

We will verify the hypotheses of Proposition~\ref{prop:integration-criterion} using a length operator which measures only the contribution of the $H$-syllables.

We group the elements of $\widetilde H$ according to their lists of nontrivial $H$-syllables. Thus, for a list $\mathbf g=(g_1,\ldots,g_m)$, the corresponding reduced words are of the form $c^{k_0}g_1c^{k_1}\ldots g_mc^{k_m}$, where $k_1,\ldots,k_{m-1}$ are nonzero and the two end exponents are arbitrary. The empty list corresponds to the powers of $c$.

For $x\in L^2(M)$, we denote by $x_{\mathbf g}$ its orthogonal projection onto the subspace spanned by the words corresponding to $\mathbf g$.

Put $n(\mathbf g):=\sum_j|g_j|$ and let $N$ be the self-adjoint operator on $L^2(M)$ acting on each of these subspaces by multiplication by $1+n(\mathbf g)$, with its maximal domain.

Note that in the definition of $n(\mathbf g)$ we do not count the powers of $c$. This allows us to work without imposing any decay condition on the Fourier coefficients of $s$.

\begin{lemma}\label{lem:commutator-estimate}
Consider the sesquilinear form $a(x,y):=\langle-iDx,y\rangle$ on $\cal A$. There exists a constant $C$ such that for every $x,y\in\cal A$ we have
$$\eq{eq:regular-nelson}
    |a(x,y)|+|a(Nx,y)-a(x,Ny)|
    \leq C\|N^{1/2}x\|_2\|N^{1/2}y\|_2.
$$
\end{lemma}

\begin{proof}
We may assume that $H$ is nontrivial. By \eqref{eq:regular-derivation}, differentiating a syllable $g$ amounts to replacing it by $hsh^{-1}g$ with coefficient $ib(g)_h$, summed over $h\in H$.

If $h\notin\{1,g\}$, this splits $g$ into two nontrivial $H$-syllables, $h$ and $h^{-1}g$, separated by $s$. Since $s$ is centered, the resulting words have one more $H$-syllable than the original word.

We first estimate the contribution of these terms to \eqref{eq:regular-nelson}. By skew-symmetry of $D$, the same estimate will then control the terms decreasing the number of $H$-syllables.

\pnplain The contribution of the terms increasing the number of syllables.

The increase in length resulting from splitting $g$ into $h$ and $h^{-1}g$ is $d_g(h):=|h|+|h^{-1}g|-|g|$. For any prefix $p$ of a shortest spelling $g=X_1\ldots X_\ell$, we have $d_g(h)\leq 2|p^{-1}h|$.

Putting $p_j:=X_1\ldots X_j$, with $p_0:=1$, and applying the triangle inequality to $b(g)=\sum_{j=1}^\ell p_{j-1}b(X_j)$, we obtain
$$\eq{eq:length-excess}
    \|(1+d_g)b(g)\|_2\leq B|g|,
$$
where $B:=\max_{X\in S}\|(1+2|\cdot|)b(X)\|_2$ is finite by \eqref{eq:weighted-cocycle}.

Fix a list $\mathbf g$ and a syllable $g_j$. For $h\notin\{1,g_j\}$, put
$$
    \mathbf g^{j,h}:=
    (g_1,\ldots,g_{j-1},h,h^{-1}g_j,g_{j+1},\ldots,g_m).
$$

Inserting $s$ between the two pieces of $g_j$ multiplies the $L^2$-norm by $\|s\|_2$, since the new Fourier exponent occupies a separate position and all the original exponents are retained. The commutator with $N$ introduces the additional factor $d_{g_j}(h)$ in absolute value.

Consequently, by the Cauchy--Schwarz inequality and \eqref{eq:length-excess}, the contribution of the splits of $g_j$ to the left-hand side of \eqref{eq:regular-nelson} is bounded above by
$$
    B\|s\|_2|g_j|\|x_{\mathbf g}\|_2
    \left(\sum_{h\notin\{1,g_j\}}
    \|y_{\mathbf g^{j,h}}\|_2^2\right)^{1/2}.
$$

Summing over $\mathbf g$ and $j$ and applying the Cauchy--Schwarz inequality again, with weight $|g_j|$, we obtain the bound
$$
    \ml
    B\|s\|_2
    \left(\sum_{\mathbf g}n(\mathbf g)
    \|x_{\mathbf g}\|_2^2\right)^{1/2}\\
    \cdot
    \left(\sum_{\mathbf g,j}|g_j|
    \sum_{h\notin\{1,g_j\}}
    \|y_{\mathbf g^{j,h}}\|_2^2\right)^{1/2}.
$$

To estimate the second factor, observe that every split can be reversed by multiplying two adjacent syllables of the resulting list $\mathbf u$. The pair of adjacent syllables determines both $h$ and the original syllable $g_j$.

Thus
$$
    \ml
    \sum_{\mathbf g,j}|g_j|
    \sum_{h\notin\{1,g_j\}}
    \|y_{\mathbf g^{j,h}}\|_2^2\\
    =\sum_{\mathbf u}\|y_{\mathbf u}\|_2^2
    \sum_j|u_ju_{j+1}|\\
    \leq 2\sum_{\mathbf u}n(\mathbf u)\|y_{\mathbf u}\|_2^2,
$$
where the last inequality follows from the fact that each syllable belongs to at most two adjacent pairs.

This bounds the contribution of all the splits by $\sqrt{2}B\|s\|_2 \|N^{1/2}x\|_2\|N^{1/2}y\|_2$.

\pnplain The contribution of the remaining terms.

For $h=1$ or $h=g$, the replacement of $g$ by $hsh^{-1}g$ amounts to multiplication by $s$ immediately to the left or to the right of $g$.

If an interior power of $c$ disappears, the number of $H$-syllables decreases. By skew-symmetry of $D$, the matrix entries for a decrease are the negative complex conjugates of the transposed entries for an increase. Thus the same estimates apply, with the roles of $x$ and $y$ interchanged.

The remaining terms preserve the list of $H$-syllables and therefore make no contribution to the commutator with $N$.

On the subspace corresponding to a fixed list $\mathbf g$, each of these terms acts by multiplication by $s$ on one of the Fourier exponent coordinates, compressed to the nonzero Fourier modes if the coordinate is an interior one. The norm of this operator is at most $\|s\|$.

Each syllable $g_j$ gives rise to at most two such operators, with coefficients of absolute value at most $B|g_j|$ by \eqref{eq:length-excess}. Consequently, the norm of the sum of these operators on the subspace corresponding to $\mathbf g$ is at most $2B\|s\|n(\mathbf g)$.

Since $N$ is scalar on each such subspace, this gives the required bound for the remaining contribution to $a(x,y)$.
\end{proof}

\begin{proof}[Completion of the proof of Theorem~\ref{thm:direct-flow}]
By construction, $\cal A$ is invariant under $N$ and is a core for every positive power of $N$. Thus Lemmas~\ref{lem:skew-symmetry} and~\ref{lem:commutator-estimate} establish the hypotheses of Proposition~\ref{prop:integration-criterion}.

Let $(\theta_t)_{t\in\RR}$ be the resulting one-parameter group of trace-preserving automorphisms of $M$.

Since $D(c)=0$, we have $\theta_t(c)=c$. Furthermore, since $\xi\cdotc s\in L(\ker\Pi)$ for every $\xi\in\ell^2(H)$, the orthogonal projections onto the spaces $\ell^2(\Pi^{-1}(g))$, $g\in H$, preserve $\cal A$ and commute with $D$ on $\cal A$. Consequently, they commute with $\overline D$ and hence with $e^{t\overline D}$. This establishes \eqref{eq:grading-preservation}.

It remains to establish \eqref{eq:limit-flow} in the operator norm. By \eqref{eq:general-displacement} and the fact that $\theta_t$ fixes $s$, the restriction of $(\theta_t)_{t\in\RR}$ to $C^\ast(H,c,s)$ is point-norm continuous. By Lemma~\ref{lem:conjugation-norm}, this algebra contains $\xi\cdotc s$ for every $\xi\in\ell^2(H)$, and hence also $Dx$ for every $x\in\cal A$.

Consequently, the identity
$$
    \theta_t(x)-x=\int_0^t\theta_r(Dx)\,dr,
$$
which holds in $L^2(M)$, also holds in the operator norm. Differentiating gives \eqref{eq:limit-flow}.

Finally, any other one-parameter group of automorphisms with the stated properties induces a strongly continuous unitary group on $L^2(M)$ whose generator extends $D$. By essential skew-adjointness of $D$, its generator must coincide with $\overline D$, which proves uniqueness.
\end{proof}

\subsection{Displacement and conjugation estimates}

We record two consequences of Theorem~\ref{thm:direct-flow} which will be used throughout the remainder of the paper. We continue with the notation of the theorem.

\begin{corollary}\label{cor:flow-word}
For every $g\in H$ and $r,t\in\RR$ we have
$$\eq{eq:regular-displacement}
    \|\theta_t(g)-e^{irts}g\|
    \leq 3|t|\|s\|\|b(g)-r\delta_1\|_2.
$$
In particular, if $b(g)=0$, then $\theta_t(g)=g$ for every $t\in\RR$. If $s=\arg(c)$ and $b(g)=\delta_1$, then $\theta_1(g)=cg$.
\end{corollary}

\begin{proof}
Since $\theta_t(s)=s$, by \eqref{eq:limit-flow} and the product rule we have
$$
    \frac{d}{dt}\big(e^{-irts}\theta_t(g)\big)
    =ie^{-irts}\theta_t((b(g)-r\delta_1)\cdotc s)\theta_t(g).
$$
By \eqref{eq:conjugation-norm}, the operator norm of the right-hand side is bounded by $3\|s\|\|b(g)-r\delta_1\|_2$. Integrating gives \eqref{eq:regular-displacement}.
\end{proof}

\begin{corollary}\label{cor:flow-conjugators}
Suppose that the restriction of $b$ to a subgroup $B\leq H$ is inner, given by $b(g)=(1-g)q$ for some $q\in\ell^2(H;\RR)$.

Then there exists a norm-continuous path of unitaries $v(t)\in L(\ker\Pi)$ such that $\theta_t(x)=v(t)xv(t)^\ast$ for every $x\in L(B)$, and
$$\eq{eq:conjugator-displacement}
    \|v(t)-1\|\leq 3|t|\|s\|\|q\|_2.
$$
\end{corollary}

\begin{proof}
Put $h(t):=\theta_t(q\cdotc s)$. As in the proof of Theorem~\ref{thm:direct-flow}, the path $h(t)$ is continuous in the operator norm. Moreover, by preservation of the grading, $h(t)$ belongs to $L(\ker\Pi)$.

Let $v(t)$ be the solution of the differential equation $\dot v(t)=ih(t)v(t)$ with $v(0)=1$. Since $h(t)$ is self-adjoint, the solution is a path of unitaries in $L(\ker\Pi)$. By \eqref{eq:conjugation-norm}, we have $\|\dot v(t)\|\leq 3\|s\|\|q\|_2$, which gives \eqref{eq:conjugator-displacement}.

On the other hand, for $g\in B$ we have $b(g)\cdotc s=q\cdotc s-g(q\cdotc s)g^\ast$, and hence by \eqref{eq:limit-flow}, $\frac{d}{dt}\theta_t(g)=i[h(t),\theta_t(g)]$. Consequently, $\frac{d}{dt}(v(t)^\ast\theta_t(g)v(t))=0$, so that $\theta_t(g)=v(t)gv(t)^\ast$. By normality, the same identity holds for every $x\in L(B)$.
\end{proof}

\section{Construction of regular cocycles}

\subsection{Linear equations over group rings}

Let $H=\langle S\mid\cal R\rangle$ be a finitely generated group acting linearly on a vector space $V$. Given values $u_X$ on the generators, expand a word by the cocycle identity as in Section~3.A. Each relation requires the corresponding group-ring linear combination of the $u_X$ to vanish; in the notation of \eqref{eq:cocycle-fox}, this is $\sum_{X\in S}\partial_X(r)u_X=0$ for $r\in\cal R$, with the coefficients evaluated in $\ZZ[H]$.

These conditions suffice, since a cocycle for the induced action of the free group which vanishes on the relators vanishes on their normal closure. In our applications we can write down the relevant equations directly from the amalgamations.

Additional requirements on the cocycle can also be expressed as linear equations over $\ZZ[H]$. For example, we may prescribe the value of $b$ at a particular element, or introduce an additional variable $q$ and require that $b(g)=(1-g)q$ for every element $g$ of a given subgroup.

In our applications we will find suitable finite systems of such equations and establish surjectivity of the corresponding matrices acting on direct sums of copies of $\ell^2(H)$. The following observation will then allow us to obtain cocycles satisfying the hypothesis of Theorem~\ref{thm:direct-flow}.

Given a word length $|\cdot|$ associated with a finite generating set of $H$, we say that a vector $\xi\in\ell^2(H)$ has exponentially decaying tails if there exist constants $C,a>0$ such that $\sum_{|h|\geq n}|\xi_h|^2\leq Ce^{-an}$ for all $n\geq 0$. This property is independent of the choice of finite generating set and is preserved by left and right multiplication by group ring elements.

\begin{lemma}\label{lem:decaying-solutions}
Let $R\colon\ell^2(H)^k\to\ell^2(H)^l$ be a surjective operator given by a matrix over $\RR[H]$. Put
$$\eq{eq:right-inverse-kernel-projection}
    J:=R^\ast(RR^\ast)^{-1},
    \qquad P:=1-JR.
$$
For every $z\in\RR[H]^l$, the columns of the form $Jz+Pa$ with $a\in\RR[H]^k$ are dense in the space of real solutions of $Ru=z$. Moreover, their entries have exponentially decaying tails.
\end{lemma}

\begin{proof}
Since $RJ=1$ and $P$ is the orthogonal projection onto $\ker R$, the density assertion follows from density of $\RR[H]^k$ in $\ell^2(H;\RR)^k$.

Put $\Delta:=RR^\ast$ and $\lambda:=\|\Delta\|^{-1}$. By invertibility of $\Delta$, we have $\|1-\lambda\Delta\|<1$, and hence
$$
    \Delta^{-1}=\lambda\sum_{j=0}^\infty(1-\lambda\Delta)^j.
$$
The partial sums up to $j=n$ are matrices over $\RR[H]$ whose entries are supported in a ball of radius $O(n+1)$, and the error in the operator norm decays exponentially in $n$.

The same assertions therefore hold for the corresponding approximations of $J$ and $P$. Applying these approximations to the finitely supported columns $z$ and $a$ proves the assertion concerning exponential decay.
\end{proof}

If $R$ has no rows, we put $P:=1$ and omit the term $Jz$. In this case the assertion of the lemma reduces to density of the group ring.

In particular, suppose that the values of a real regular cocycle $b$ on a finite generating set of $H$ are obtained by applying rows over the group ring to a column of the form $Jz+Pa$ as in Lemma~\ref{lem:decaying-solutions}. Then these values have exponentially decaying tails, and hence $b$ satisfies the hypothesis \eqref{eq:weighted-cocycle} of Theorem~\ref{thm:direct-flow}.

\subsection{Prescribing cocycle values}

To illustrate the systems of equations we will consider, let $r:=[X,Y]=XYX^{-1}Y^{-1}$ and $H:=\langle X,Y,t\mid [t,r]=1\rangle$. Thus $H$ is the amalgamated free product of $F(X,Y)$ and the free abelian group $A:=\langle r,t\rangle$ over $\langle r\rangle$.

We prescribe the values $b(X):=u_X$, $b(Y):=u_Y$ of a cocycle on $F(X,Y)$, and require its restriction to $A$ to be inner, with potential $q$. The only compatibility condition is that $b(r)=(1-r)q$. By \eqref{eq:cocycle-fox}, this condition can be written as $Ru=0$, where $u:=(u_X,u_Y,q)^{\mathsf t}$ and
$$
    R=\begin{pmatrix}1-XYX^{-1}&X-r&-(1-r)\end{pmatrix}.
$$
By Lemma~\ref{lem:decaying-solutions}, surjectivity of $R$ will allow us to obtain exponentially decaying solutions dense in its kernel. We will also want to prescribe the value of the cocycle at certain elements of $H$, which amounts to adjoining another row to this matrix.

To establish the surjectivity of such matrices, we begin with a spectral gap criterion.

\begin{lemma}\label{lem:cyclic-gap}
Let $H$ be a group and let $r\in H$ be an element of infinite order such that $r$ and $h$ freely generate a subgroup of $H$ for every $h\notin C:=\langle r\rangle$.

Let $\varphi_C$ denote the state on $C_r^\ast(H)$ given by $\varphi_C(g):=1$ for $g\in C$ and $\varphi_C(g):=0$ otherwise.

For every positive element $A\in C_r^\ast(H)$, the operator $A+(1-r)(1-r)^\ast$ is invertible if and only if $\varphi_C(A)>0$.
\end{lemma}

\begin{proof}
Since $C$ is amenable, the quasi-regular representation associated with $C$ is weakly contained in the regular representation (see \cite{BekkaHarpeValette}), and hence $\varphi_C$ is indeed a state on $C_r^\ast(H)$.

Suppose that $\varphi$ is a state on $C_r^\ast(H)$ satisfying $\varphi((1-r)(1-r)^\ast)=0$. Then the corresponding GNS vector is fixed by $r$. In particular, $\varphi(r^j)=1$ and $\varphi(r^jhr^{-j})=\varphi(h)$ for every $j\in\ZZ$ and $h\in H$.

For $h\notin C$, the elements $r^jhr^{-j}$, $j\in\ZZ$, form a free family of Haar unitaries. By \eqref{eq:free-khintchine}, we have
$$
    \left\|\frac{1}{m}\sum_{j=1}^m r^jhr^{-j}\right\|
    \leq\frac{3}{\sqrt m}.
$$
Consequently, $\varphi(h)=0$ for every $h\notin C$, and hence $\varphi=\varphi_C$.

The assertion now follows from the fact that a positive element of a unital $C^\ast$-algebra is invertible if and only if no state vanishes on it.
\end{proof}

We will consider groups obtained from a free product $H_0:=F(S_0)\ast A_1\ast\ldots\ast A_k$ by successive amalgamations
$$\eq{eq:cocycle-tower}
    H_j:=H_{j-1}\ast_{\langle r_j\rangle} A_{k+j},
    \qquad j=1,\ldots,m,
$$
where $S_0$ is finite, the groups $A_i$ are finitely generated, and the amalgamated subgroups are infinite cyclic.

Given a group $D$ and subgroups $A_1,\ldots,A_l$ of $D$, we will be interested in elements $r\in D$ satisfying the following two conditions:
\begin{enumerate}
    \item[(i)] The element $r$ has infinite order, and $r$ and $h$ freely generate a subgroup of $D$ for every $h\notin\langle r\rangle$.
    \item[(ii)] No nonzero power of $r$ is conjugate into any of the groups $A_i$.
\end{enumerate}
In the construction \eqref{eq:cocycle-tower}, we require that $r_j$ satisfies these conditions in $H_{j-1}$ with respect to $A_1,\ldots,A_{k+j-1}$.

Put $H:=H_m$ and let $V$ be a vector space equipped with a linear action of $H$. We will construct cocycles $b\colon H\to V$ by prescribing their values on the free generators of $F(S_0)$ and requiring their restrictions to the groups $A_i$ to be inner.

Thus we consider columns of vectors in $V$ of the form $u:=((u_X)_{X\in S_0},q_1,\ldots,q_{k+m})^{\mathsf t}$ and prescribe $b(X):=u_X$ for $X\in S_0$ and $b(a):=(1-a)q_i$ for $a\in A_i$. We refer to the vectors $q_i$ as potentials.

For each $g\in H$, choose a spelling in terms of elements of $S_0$ and the groups $A_i$. Using the cocycle identity and the above prescriptions, we can express the value $b(g)$ in the form $E_gu$, where $E_g$ is a row over $\ZZ[H]$.

For the elements $r_j$, we choose spellings in the preceding group $H_{j-1}$, so that $E_{r_j}$ involves only the variables $u_X$ and $q_1,\ldots,q_{k+j-1}$.

The compatibility conditions for the successive amalgamations are
$$\eq{eq:potential-rows}
    E_{r_j}u-(1-r_j)q_{k+j}=0,
    \qquad j=1,\ldots,m.
$$
We denote by $R$ the matrix over $\ZZ[H]$ given by these equations.

By the universal property of amalgamated free products, every column $u$ satisfying $Ru=0$ determines a cocycle $b$ with the prescribed values. In particular, on $\ker R$ the evaluation $E_gu$ does not depend on the choice of spelling of $g$.

We denote by $J_0$ the column over $\ZZ[H]$ which associates to a vector $q\in V$ the data corresponding to the inner cocycle $g\mapsto(1-g)q$, namely the values $(1-X)q$ on the free generators and the potentials $q_1=\ldots=q_{k+m}=q$. In particular,
$$\eq{eq:inner-column}
    RJ_0=0,\qquad E_gJ_0=1-g
    \qquad (g\in H).
$$

\begin{lemma}\label{lem:potential-gap}
Suppose that $R$ is surjective as an operator on the corresponding direct sums of copies of $\ell^2(H)$.

Let $r\in H$ satisfy conditions (i) and (ii) with respect to $A_1,\ldots,A_{k+m}$. Then the matrix obtained by adjoining the row $E_r$ to $R$ is surjective.
\end{lemma}

\begin{proof}
Let $P$ denote the orthogonal projection onto $\ker R$, given by \eqref{eq:right-inverse-kernel-projection}.

It suffices to show that $E_rP$ is surjective, or equivalently that the positive element $E_rPE_r^\ast$ of $C_r^\ast(H)$ is invertible.

By \eqref{eq:inner-column}, we have $PJ_0=J_0$ and $E_rJ_0=1-r$. Consequently,
$$
    (1-r)(1-r)^\ast
    =E_rPJ_0J_0^\ast PE_r^\ast
    \leq\|J_0\|^2 E_rPE_r^\ast.
$$
Thus, by condition (i) and Lemma~\ref{lem:cyclic-gap}, it suffices to show that $\varphi_C(E_rPE_r^\ast)>0$, where $C:=\langle r\rangle$.

Put $\Omega:=H/C$ and $o:=C$. Since $C$ is amenable, the quasi-regular representation of $H$ on $\ell^2(\Omega)$ extends to a representation of $C_r^\ast(H)$. In particular, $R$ remains surjective in this representation, and the image $P_\Omega$ of $P$ is the orthogonal projection onto its kernel.

Since $\varphi_C(E_rPE_r^\ast)=\|P_\Omega E_r^\ast\delta_o\|_2^2$, our task is now to show that $P_\Omega E_r^\ast\delta_o\neq 0$.

Suppose otherwise. Then there exists a column $f$ of vectors in $\ell^2(\Omega)$ satisfying
$$\eq{eq:coset-obstruction}
    E_r^\ast\delta_o=R^\ast f,
$$
where we use the same notation for matrices over the group ring acting in the quasi-regular representation.

By condition (ii), each $A_i$ acts freely on $\Omega$. We will use this to show that $f$ is finitely supported.

Indeed, by the triangular form of the equations \eqref{eq:potential-rows}, the coordinate of $R^\ast f$ corresponding to $q_{k+m}$ is $-(1-r_m^{-1})f_m$.

Thus $(1-r_m^{-1})f_m$ is finitely supported. Since all orbits of $r_m$ on $\Omega$ are infinite and $f_m$ is square-summable, it follows that $f_m$ is finitely supported.

Subtracting the contribution of the last row of $R$ and proceeding inductively, we conclude that the entire column $f$ is finitely supported. If $R$ has no rows, this assertion is vacuous.

Consequently, we may test \eqref{eq:coset-obstruction} against arbitrary columns of functions on $\Omega$, without requiring square-summability.

Choose a function $F\colon H\to\RR$ satisfying $F(hr^j)=F(h)+j$ for every $h\in H$ and $j\in\ZZ$. The formula $b(g)(hC):=F(h)-F(g^{-1}h)$ defines a cocycle of $H$ with values in the space of all real-valued functions on $\Omega$, and we have $b(r)(o)=1$.

Since each $A_i$ acts freely on $\Omega$, the restriction of $b$ to $A_i$ is inner in this function space. Indeed, choosing an origin $v$ in each $A_i$-orbit and putting $q_i(av):=b(a)(av)$, we obtain $b(a)=(1-a)q_i$ for every $a\in A_i$.

Thus the column $u$ consisting of the values $b(X)$, $X\in S_0$, and the potentials $q_i$ satisfies $Ru=0$ and $E_ru=b(r)$. Testing \eqref{eq:coset-obstruction} against $u$ gives $1=\langle E_ru,\delta_o\rangle =\langle Ru,f\rangle=0$, a contradiction.

\end{proof}

\begin{corollary}\label{cor:tower-gap}
The compatibility matrix $R$ associated with the construction \eqref{eq:cocycle-tower} is surjective.
\end{corollary}

\begin{proof}
We proceed by induction on the number of amalgamations, the assertion for $m=0$ being immediate.

Consider the passage from $H_{j-1}$ to $H_j$. By the assumptions on $r_j$, the induction hypothesis and Lemma~\ref{lem:potential-gap}, the matrix obtained by adjoining the row $E_{r_j}$ to the compatibility matrix for $H_{j-1}$ is surjective.

In particular, adjoining instead the row $E_{r_j}u-(1-r_j)q_{k+j}$, with the additional variable $q_{k+j}$, gives a surjective matrix over $H_{j-1}$.

It remains surjective over $H_j$, since the restriction of the left regular representation of $H_j$ to $H_{j-1}$ is a direct sum of copies of the left regular representation of $H_{j-1}$.
\end{proof}

\begin{proposition}\label{prop:exact-cocycle}
Let $H$ be obtained by the construction \eqref{eq:cocycle-tower} and let $r\in H$ satisfy conditions (i) and (ii) stated after \eqref{eq:cocycle-tower}, with respect to $A_1,\ldots,A_{k+m}$.

Then there exists a real regular cocycle $b$ of $H$ satisfying $b(r)=\delta_1$ and whose restrictions to the groups $A_i$ are inner.

Moreover, the values of $b$ and the corresponding potentials have exponentially decaying tails.
\end{proposition}

\begin{proof}
By Corollary~\ref{cor:tower-gap} and Lemma~\ref{lem:potential-gap}, the matrix of the system $Ru=0$, $E_ru=\delta_1$ is surjective. By Lemma~\ref{lem:decaying-solutions}, we may choose a real solution whose entries have exponentially decaying tails.

The corresponding cocycle has all the required properties.
\end{proof}

\begin{remark}
Condition (ii) is necessary for the existence of a cocycle as in Proposition~\ref{prop:exact-cocycle}. Indeed, if $b(r)=\delta_1$, then for every positive integer $n$ we have $b(r^n)=\sum_{j=0}^{n-1}\delta_{r^j}$ and $\|b(r^n)\|_2=\sqrt n$. On the other hand, a cocycle whose restriction to a subgroup is inner is bounded on that subgroup and on each of its conjugates.
\end{remark}

We record explicitly the two cases in which we will apply Proposition~\ref{prop:exact-cocycle}.

\begin{corollary}\label{cor:exact-free-cocycle}
Let $H=F(X_1,\ldots,X_n)$ and let $W\in H\setminus\{1\}$ be an element which is neither a proper power nor conjugate to a power of one of the generators.

Then there exists a real regular cocycle $b$ of $H$ with exponentially decaying tails satisfying $b(W)=\delta_1$ and such that the restriction of $b$ to each $\langle X_i\rangle$ is inner.
\end{corollary}

\begin{proof}
Write $H$ as the free product of the infinite cyclic groups $A_i:=\langle X_i\rangle$.

Since $W$ is not a proper power, its centralizer is $\langle W\rangle$, and hence condition (i) is satisfied.

Moreover, if a nonzero power of $W$ is conjugate into $A_i$, then the same conjugate of $W$ belongs to the centralizer of a nontrivial element of $A_i$, which is $A_i$ itself. This contradicts the assumptions on $W$ and establishes condition (ii).

The assertion now follows from Proposition~\ref{prop:exact-cocycle}.
\end{proof}

\begin{corollary}\label{cor:exact-limit-cocycle}
Let $H$ be a limit group obtained from a finitely generated free group by successive extensions of cyclic centralizers $H_j=H_{j-1}\ast_{\langle r_j\rangle} A_j$ for $j=1,\ldots,m$, where $r_j\neq 1$, $C_{H_{j-1}}(r_j)=\langle r_j\rangle$ and $A_j=\langle r_j\rangle\times\ZZ^{d_j}$ with $1\leq d_j<\infty$.

For every nontrivial element $r\in H$ satisfying $C_H(r)=\langle r\rangle$, there exists a real regular cocycle $b$ of $H$ with exponentially decaying tails satisfying $b(r)=\delta_1$.
\end{corollary}

\begin{proof}
Recall that in a limit group the centralizer of every nontrivial element is abelian, and any two noncommuting elements freely generate a subgroup. Both assertions follow from the definition of limit groups as fully residually free groups.

In particular, every nontrivial element $r$ with $C_H(r)=\langle r\rangle$ satisfies condition (i).

Moreover, if a nonzero power of $r$ belongs to a conjugate of some $A_i$, then that entire conjugate belongs to the centralizer of this power of $r$. Since this centralizer is abelian and contains $r$, it follows that the conjugate of $A_i$ is contained in $C_H(r)=\langle r\rangle$, a contradiction.

Thus condition (ii) is also satisfied. The same argument applies to each attaching element $r_j$ in the preceding group $H_{j-1}$, with respect to $A_1,\ldots,A_{j-1}$.

Consequently, Proposition~\ref{prop:exact-cocycle} applies.
\end{proof}

\subsection{Small cocycles with prescribed restrictions}

We will now construct cocycles which are small on a prescribed finite subset of a group, but whose value at some element is close to $\delta_1$.

We return to the groups considered in Section~5.B, retaining the notation introduced there.

The integrality hypothesis in the next lemma holds for locally indicable groups by the theorem of Jaikin-Zapirain and L\'opez-\'Alvarez \cite[Theorem~1.1]{JaikinLopezAlvarez}.

\begin{lemma}\label{lem:positive-cocycle}
Assume that the von Neumann dimensions of kernels of matrices over $\ZZ[H]$ are integers. Suppose that one of the groups $A_i$ is amenable and put $C:=hA_ih^{-1}$ for some $h\in H$.

For every $y\in H\setminus C$, there exists a real regular cocycle $b_0$ of $H$ satisfying the following conditions.

\pn The cocycle $b_0$ vanishes on $C$.

\pn The restriction of $b_0$ to each $A_j$ is inner, given by a potential $p_j$.

\pn The values of $b_0$ and the potentials $p_j$ belong to $C_r^\ast(H)$ and have exponentially decaying tails.

\pn The element $b_0(y)$, regarded as an operator in $L(H)$, is positive and injective.
\end{lemma}

\begin{proof}
Let $P$ denote the orthogonal projection onto $\ker R$, given by \eqref{eq:right-inverse-kernel-projection} using Corollary~\ref{cor:tower-gap}. For $u\in\ker R$, the corresponding cocycle $g\mapsto E_gu$ satisfies $E_gu=(1-g)(E_hu+hq_i)$ for $g\in C$. We denote by $Q$ the row over $\ZZ[H]$ given by $Qu:=E_hu+hq_i$.

Subtracting the inner cocycle corresponding to $Qu$, we obtain a cocycle
$$\eq{eq:normalized-cocycle}
    b_u(g):=E_gu-(1-g)Qu
$$
which vanishes on $C$ and whose restriction to each $A_j$ is inner, with potential $q_j-Qu$.

Put $L_y:=E_y-(1-y)Q$. We claim that $L_y(\ker R)$ is dense in $\ell^2(H)$.

First we show that $L_yP\neq 0$. Since $C$ is amenable, the quasi-regular representation of $H$ on $\ell^2(H/C)$ extends to a representation of $C_r^\ast(H)$.

In this representation, consider the column $u$ whose only nonzero entry is $q_i:=h^{-1}\delta_C$. Since $q_i$ is invariant under the action of $A_i$, the column $u$ satisfies $Ru=0$ and gives rise to the zero cocycle.

In particular, $Pu=u$, $E_yu=E_hu=0$ and $Qu=\delta_C$. Consequently, $L_yPu=-(1-y)\delta_C\neq 0$, where the inequality follows from $y\notin C$. This proves that $L_yP\neq 0$ in the quasi-regular representation, and hence also in the regular representation.

By the integrality assumption, we have
$$
    \dim_H\overline{L_y(\ker R)}
    =\dim_H\ker R
    -\dim_H\ker\begin{pmatrix}R\\L_y\end{pmatrix}
    \in\ZZ.
$$
Since this dimension is positive and at most one, it must be equal to one. This proves the claim.

We now take $u:=PL_y^\ast\delta_1$ and define $b_0:=b_u$ by \eqref{eq:normalized-cocycle}. By construction, $b_0(y)$ is the vector corresponding to the positive operator $L_yPL_y^\ast$, which is injective by the claim.

Since $P$ belongs to a matrix algebra over $C_r^\ast(H)$, the values of $b_0$ and the corresponding potentials belong to $C_r^\ast(H)$. The assertion concerning exponential decay follows from Lemma~\ref{lem:decaying-solutions}.
\end{proof}

\begin{proposition}\label{prop:small-cocycles}
Let $H$ and $C$ satisfy the assumptions of Lemma~\ref{lem:positive-cocycle}, and let $x\in C$ and $y\in H$ freely generate a subgroup of $H$.

For every finite subset $E\subseteq H$ and every $\eps>0$, there exist an element $l\in\langle x,y\rangle$ and a real regular cocycle $b$ of $H$ with exponentially decaying values, satisfying the following conditions.

\pn We have $\|b(g)\|_2<\eps$ for every $g\in E$ and $\|b(l)-\delta_1\|_2<\eps$.

\pn The cocycle $b$ vanishes on $C$.

\pn For each $A_j$, the restriction of $b$ to $A_j$ is inner, given by a potential $q_j$ satisfying $\|q_j\|_2<\eps$.
\end{proposition}

\begin{proof}
Since $C$ is amenable, $y\notin C$. Take $b_0$ and its potentials $p_j$ from Lemma~\ref{lem:positive-cocycle}, and put $T:=b_0(y)$. Thus $T$ is positive and injective, and $b_0(x)=0$.

Put $F:=\langle x,y\rangle$. By \cite[Lemma~4.3]{ShlyakhtenkoSemicircular}, applied with $a=y$, $b=x$ and tolerance $1/(2n^2)$, there are real cocycles $d_n\colon F\to\RR[F]$ and words $l_n\in F$ with
$$
    d_n(x)=0,\qquad \|k_n\|_2<n^{-2},\qquad
    \|d_n(l_n)-1\|_2<n^{-2},\qquad k_n:=d_n(y).
$$
Indeed, the cited lemma gives $k_n=(1-y)\xi_n$ with $\|\xi_n\|_2<1/(2n^2)$.

We want to solve $Tf_n=k_n$ with $f_n$ small. We can do this after cutting down on the right by a projection close to $1$. Put
$$
    e_n=1_{[1/n,\infty)}(T),\qquad
    p_n'=\operatorname{proj}_{\ker((1-e_n)k_n)},\qquad
    f_n=(T^{-1}e_n)k_np_n',
$$
where $T^{-1}e_n$ denotes the bounded spectral inverse on $e_n$, extended by zero. By polar decomposition $\tau(1-p_n')\leq\tau(1-e_n)\to0$. Also
$$
    \|f_n\|_2\leq n\|k_n\|_2<n^{-1},\qquad Tf_n=e_nk_np_n'=k_np_n'.
$$
Thus the two cocycles $b_0(\,\cdot\,)f_n$ and $d_n(\,\cdot\,)p_n'$ agree on $x$ and $y$, hence on $F$. In particular,
$$
    \|b_0(l_n)f_n-1\|_2\leq \|d_n(l_n)-1\|_2+\|1-p_n'\|_2\longrightarrow0 .
$$
For each fixed $g$ and $j$, the vectors $b_0(g)f_n$ and $p_jf_n$ tend to zero in $L^2$, since the left multipliers are bounded. Choose $n$ so that all required inequalities are strict. The operators defining $f_n$ have real Fourier coefficients by invariance under coefficientwise conjugation. With $l_n$ now fixed, we may approximate $f_n$ in $L^2$ by $f\in\RR[H]$ preserving these finitely many inequalities. Then $b(g):=b_0(g)f$ vanishes on $C$, has potentials $p_jf$ and retains exponential decay, as required.
\end{proof}

\begin{corollary}\label{prop:small-limit-cocycles}
Let $G$ be a nonabelian limit group and let $A,B_1,\ldots,B_k$ be abelian subgroups of $G$. Then there exists an embedding of $G$ into an iterated extension of cyclic centralizers $H$ with the following property.

For every finite subset $E\subseteq H$ and every $\eps>0$, there exist an element $l\in G$ and a real regular cocycle $b$ of $H$ with exponentially decaying values, satisfying the following conditions.

\pn We have $\|b(g)\|_2<\eps$ for every $g\in E$ and $\|b(l)-\delta_1\|_2<\eps$.

\pn The cocycle $b$ vanishes on $A$.

\pn For each $i$, the restriction of $b$ to $B_i$ is inner, given by $b(g)=(1-g)q_i$ for some real vector $q_i\in\ell^2(H)$ satisfying $\|q_i\|_2<\eps$.
\end{corollary}

\begin{proof}
By the embedding theorem for limit groups, we may regard $G$ as a subgroup of an iterated extension of cyclic centralizers $H$ as in Corollary~\ref{cor:exact-limit-cocycle} (see \cite[Lemma~1.12(2), Remark~1.14 and Theorem~1.15]{WiltonHall}).

Consider each nontrivial subgroup in the list $A,B_1,\ldots,B_k$ in turn. Its centralizer in the current tower group is maximal abelian. If it is noncyclic, it is conjugate into one of the groups $A_j$ by repeated application of \cite[Lemma~1.12(2)]{WiltonHall}, since the initial free group has no noncyclic abelian subgroup. If it is cyclic, extend this entire centralizer by a direct factor $\ZZ$. In either case the given subgroup now lies in a conjugate of some $A_j$, and this inclusion persists at later stages.

If $A$ is nontrivial, choose $x\in A\setminus\{1\}$. Otherwise choose any nontrivial $x\in G$ and apply the same procedure to $\langle x\rangle$.

Let $C$ be the chosen conjugate of $A_j$ containing $A$ and $x$. Since $G$ is nonabelian and centralizers of nontrivial elements in limit groups are abelian, there exists $y\in G$ which does not commute with $x$. Thus $x$ and $y$ freely generate a subgroup of $G$.

Note that every limit group is locally indicable: any nontrivial finitely generated subgroup admits a homomorphism with nontrivial image in a free group, and hence admits an epimorphism onto $\ZZ$. Therefore $H$ satisfies the integrality assumption of Lemma~\ref{lem:positive-cocycle}.

For each nontrivial $B_i$, choose $h_i\in H$ and an index $j(i)$ such that $B_i\subseteq h_iA_{j(i)}h_i^{-1}$.

Apply Proposition~\ref{prop:small-cocycles} with the finite set $E$ enlarged to contain all the $h_i$, and with tolerance $\eps/2$. This gives a cocycle $b$ vanishing on $C$, with potentials $p_j$ on the groups $A_j$, and an element $l\in\langle x,y\rangle\leq G$.

In particular, $b$ vanishes on $A$. By the cocycle identity, the restriction of $b$ to $B_i$ is inner, with potential $q_i:=b(h_i)+h_ip_{j(i)}$. By construction, $\|q_i\|_2\leq\|b(h_i)\|_2+\|p_{j(i)}\|_2<\eps$. For trivial $B_i$ we simply take $q_i:=0$. The remaining assertions follow directly from Proposition~\ref{prop:small-cocycles}.
\end{proof}

\section{Relative free absorption}

\subsection{A successive approximation lemma}

\begin{lemma}\label{lem:successive-approximation}
Let $M\subseteq N$ be tracial von Neumann algebras with $M=W^\ast(X)$ and $N=W^\ast(X\cup Y)$, where $X$ is finite and $Y$ is finite or countable.

Suppose that for every $y\in Y$, every finite subset $Y_0\subseteq Y\setminus\{y\}$ and every $\eps>0$, there exists a trace-preserving automorphism $\al$ of $N$ such that
$$\eq{eq:successive-approximation-hypotheses}
    \|\al(x)-x\|<\eps\qquad (x\in X\cup Y_0),
    \qquad \operatorname{dist}_2(y,\al(M))<\eps.
$$
Then the following hold.

\pn For every $\eps>0$ there exists a trace-preserving isomorphism $\Phi\colon M\to N$ such that $\|\Phi(x)-x\|<\eps$ for every $x\in X$.

\pn {Let $A,B_1,\ldots,B_k$ be von Neumann subalgebras of $M$. Suppose that the automorphisms $\al$ above can always be chosen to fix $A$ pointwise and to act on each $B_j$ by conjugation by a unitary $u_j$ with $\|u_j-1\|<\eps$.

Then the isomorphism $\Phi$ in (1) can additionally be chosen to fix $A$ pointwise and to act on each $B_j$ by conjugation by a unitary $v_j$ with $\|v_j-1\|<\eps$.}
\end{lemma}

\begin{proof}
\pnplain We first show that for every finite subset $E\subseteq N$ and every $\eps>0$, there exists a trace-preserving automorphism $\al$ of $N$ such that $\|\al(x)-x\|<\eps$ for every $x\in X$ and $\operatorname{dist}_2(z,\al(M))<\eps$ for every $z\in E$. When the additional hypotheses of (2) hold, we require also that $\al$ fixes $A$ pointwise and has implementing unitaries at distance less than $\eps$ from $1$ on the $B_j$.

By approximation, it suffices to consider $E\subseteq N_J:=W^\ast(X\cup J)$ for a finite subset $J\subseteq Y$. We proceed by induction on $|J|$, the case $J=\emptyset$ being immediate.

Fix $y\in J$ and approximate the elements of $E$ by $\ast$-polynomials in $X\cup J$. Choose an automorphism $\al_1$ as in \eqref{eq:successive-approximation-hypotheses} with $Y_0=J\setminus\{y\}$. In the approximating polynomials, replace $y$ by its conditional expectation onto $\al_1(M)$ and every other variable $x$ by $\al_1(x)$. By choosing the tolerance sufficiently small, the resulting elements of $\al_1(N_{J\setminus\{y\}})$ approximate the elements of $E$ arbitrarily well. Applying the inductive hypothesis to their preimages under $\al_1$, we obtain an automorphism $\al_2$ such that $\al:=\al_1\circ\al_2$ has the required properties. Here the conditional expectations are uniformly bounded in operator norm, so the approximation of each polynomial follows by a telescoping expansion. In the induction we may require both automorphisms to move $X$ by less than $\eps/2$ and, in the relative case, to satisfy the corresponding fixation and conjugation requirements with tolerance $\eps/2$. These bounds add under composition, by the formula for implementing unitaries below.

Now enumerate $X\cup Y$ as $z_1,z_2,\ldots$, allowing repetitions if necessary, and put $\sigma_0:=\operatorname{id}_N$. By repeatedly applying the assertion above to $\sigma_{k-1}^{-1}(z_i)$, $1\leq i\leq k$, we construct automorphisms $\sigma_k:=\sigma_{k-1}\circ\al_k$ and $\ast$-polynomials $P_{i,k}$ such that
$$
    \|\al_k(x)-x\|<\eps_k\qquad (x\in X),
    \qquad
    \|z_i-P_{i,k}(\sigma_k(X))\|_2<2^{-k}.
$$
At each step choose $\eps_k<2^{-k}\eps$ sufficiently small so that the values of all previously constructed polynomials change by less than $2^{-k}$.

By summability, the limits $\Phi(x):=\lim_k\sigma_k(x)$ exist in the operator norm and satisfy $\|\Phi(x)-x\|<\eps$. Since the joint $\ast$-moments are preserved, $\Phi$ extends to a trace-preserving embedding of $M$ into $N$. By polynomial approximation and tracial isometry, we also have $\sigma_k(a)\to\Phi(a)$ in the tracial norm for every $a\in M$.

Moreover, for every $k\geq i$,
$$
    \|z_i-P_{i,k}(\Phi(X))\|_2
    \leq 2^{-k}+\sum_{l>k}2^{-l}=2^{1-k}.
$$
Thus $\Phi(M)=N$.

\pnplain We carry out the same construction, choosing the automorphisms to satisfy the additional hypotheses. Pointwise fixation of $A$ is preserved under composition. If $\al$ and $\beta$ act on $B_j$ by conjugation by $u_j$ and $v_j$, respectively, then $\al\circ\beta$ acts on $B_j$ by conjugation by $\al(v_j)u_j$, whose distance from $1$ is at most $\|v_j-1\|+\|u_j-1\|$.

For each $j$ choose the implementer $u_{j,k}$ for $\al_k$ on $B_j$ with $\|u_{j,k}-1\|<\eps_k$. Starting from $v_{j,0}:=1$, put $v_{j,k}:=\sigma_{k-1}(u_{j,k})v_{j,k-1}$. Then $v_{j,k}$ implements $\sigma_k$ on $B_j$ and $\|v_{j,k}-v_{j,k-1}\|<\eps_k$. Thus $v_{j,k}$ converges in operator norm to a unitary $v_j$ with $\|v_j-1\|<\eps$. Pointwise tracial convergence on $M$ gives $\Phi|_{B_j}=\operatorname{Ad}(v_j)|_{B_j}$ and $\Phi|_A=\operatorname{id}_A$.
\end{proof}

\begin{remark}\label{rem:successive-approximation}
Lemma~\ref{lem:successive-approximation} remains valid if
all occurrences of the operator norm in its statement are
replaced by the tracial norm.

Indeed, the same proof applies, since polynomial evaluation
is continuous in the tracial norm on operator-norm bounded
sets, and both the operator-norm balls and the unitary group
of $N$ are complete in the tracial norm.
\end{remark}

\subsection{Proof of Theorem~\ref{thm:limit-group-absorption}}

Let $G$ be a nonabelian limit group and let $A,B_1,\ldots,B_k$ be abelian subgroups of $G$. Choose an embedding of $G$ into an iterated extension of centralizers $H$ as in Corollary~\ref{prop:small-limit-cocycles}.

Let $F_\infty$ be the free group on generators $c_1,c_2,\ldots$ and let $\Pi\colon H\ast F_\infty\to H$ be the natural epimorphism sending all the $c_i$ to $1$.

Choose a set $T$ of representatives of the right cosets of $G$ in $H$, with $1\in T$, and put $Y:=\{hc_i h^{-1}:h\in T,\ i\geq 1\}$. By the normal form for free products, $\ker\Pi$ is freely generated by the elements $hc_i h^{-1}$, $h\in H$, $i\geq 1$. Since every element of $H$ can be written uniquely in the form $gt$, with $g\in G$ and $t\in T$, it follows that
$$\eq{eq:subgroup-free-product}
    \Pi^{-1}(G)=G\ast F(Y).
$$
In particular, putting $M:=L(G)$ and $N:=L(\Pi^{-1}(G))$, we have $N=M\ast L(F(Y))$.

Let $X$ be a finite generating set of $G$, which we may enlarge to contain any prescribed finite subset of $G$. We will verify the hypotheses of Lemma~\ref{lem:successive-approximation} for $M\subseteq N$, with generating sets $X$ and $Y$, and with the additional subalgebras $L(A),L(B_1),\ldots,L(B_k)$.

Fix $y\in Y$, a finite subset $Y_0\subseteq Y\setminus\{y\}$ and $\eps>0$.

By permuting the elements of $Y$, we obtain an automorphism $\gamma$ of $N$ fixing $M$ pointwise, such that $\gamma(y)=c_1$ and $\gamma(Y_0)\subseteq\{c_2,c_3,\ldots\}$.

Apply Corollary~\ref{prop:small-limit-cocycles} with $E=X$ and tolerance $\eps/(3\pi)$ to obtain a regular cocycle $b$ of $H$ and an element $l\in G$.

Taking $s:=\arg(c_1)$, Theorem~\ref{thm:direct-flow} gives a one-parameter group of automorphisms $\theta_t$ of $L(H\ast\langle c_1\rangle)$. We extend these automorphisms to $L(H\ast F_\infty)$ by fixing the remaining free generators $c_i$ pointwise.

By \eqref{eq:grading-preservation}, the resulting automorphisms preserve the grading associated with $\Pi$ and hence restrict to automorphisms of $N$. By Corollaries~\ref{cor:flow-word} and~\ref{cor:flow-conjugators}, we have $\|\theta_1(g)-g\|<\eps$ for $g\in X$ and $\|\theta_1(l)-c_1l\|<\eps$. Moreover, $\theta_1$ fixes $L(A)$ pointwise and acts on each $L(B_j)$ by conjugation by a unitary $v_j\in L(\ker\Pi)$ with $\|v_j-1\|<\eps$.

By Lemma~\ref{lem:free-product-identities}(1), there is an automorphism $\beta$ of $N$ fixing $M$ and $Y\setminus\{c_1\}$ pointwise and sending $c_1$ to $c_1l^{-1}$.

Put $\al:=\gamma^{-1}\circ\beta\circ\theta_1\circ\gamma$. Then $\|\al(g)-g\|<\eps$ for every $g\in X$, and $\al$ fixes $Y_0$ pointwise. Furthermore, $\|\al(l)-y\|=\|\theta_1(l)-c_1l\|<\eps$, and hence $\operatorname{dist}_2(y,\al(M))<\eps$.

Finally, $\al$ fixes $L(A)$ pointwise and acts on each $L(B_j)$ by conjugation by the unitary $\gamma^{-1}(\beta(v_j))$, whose distance from $1$ is less than $\eps$.

Thus \eqref{eq:successive-approximation-hypotheses} and the relative hypotheses of Lemma~\ref{lem:successive-approximation} are satisfied. Since $Y$ is countably infinite, the lemma gives the required isomorphism $\Phi\colon L(G)\to L(G)\ast L(F_\infty)$.

\section{Proof of Theorem~\ref{thm:limit-groups}}

We first show how to remove an amalgamation relation while preserving the grading over the original group.

\begin{lemma}\label{lem:graded-amalgamation}
Let $D$ be an iterated extension of cyclic centralizers as in Corollary~\ref{cor:exact-limit-cocycle}, and let $r\in D$ satisfy $C_D(r)=\langle r\rangle$, with $r\neq 1$.

Let $A$ be a finitely generated free abelian group containing $\langle r\rangle$ as a direct factor and put $H:=D\ast_{\langle r\rangle} A$.

There exists a trace-preserving isomorphism
$$
    \Psi\colon L(D\ast A)\to L(H\ast\langle c\rangle)
$$
preserving the gradings associated with the natural epimorphisms $\Lambda\colon D\ast A\to H$ and $\Pi\colon H\ast\langle c\rangle\to H$.
\end{lemma}

\begin{proof}
By Corollary~\ref{cor:exact-limit-cocycle}, there exists a real regular cocycle $b$ of $D$ with exponentially decaying values satisfying $b(r)=\delta_1$.

Taking $s:=\arg(c)$, Theorem~\ref{thm:direct-flow} and Corollary~\ref{cor:flow-word} give an automorphism $\beta$ of $L(D\ast\langle c\rangle)$ satisfying $\beta(r)=cr$ and preserving the grading associated with the natural epimorphism onto $D$.

Using Lemma~\ref{lem:free-product-identities}(1) and then applying $\beta^{-1}$ to the resulting decomposition, we obtain
$$
    L(D\ast\langle c\rangle)
    =L(D)\ast W^\ast(cr)
    =\beta^{-1}(L(D))\ast L(\langle r\rangle).
$$
Taking the amalgamated free product with $L(A)$ over $L(\langle r\rangle)$ and using Lemma~\ref{lem:free-product-identities}(2) with $v=1$, we obtain
$$
    \ml
    L(H\ast\langle c\rangle)
    =L(D\ast\langle c\rangle)\ast_{L(\langle r\rangle)}L(A)\\
    =\beta^{-1}(L(D))\ast L(A).
$$
Thus the prescriptions $\Psi(g):=\beta^{-1}(g)$ for $g\in D$ and $\Psi(a):=a$ for $a\in A$ determine the required isomorphism.

By \eqref{eq:grading-preservation}, we have $\Psi(g)\in\ell^2(\Pi^{-1}(g))$ for every $g\in D$. The analogous assertion for elements of $A$ follows immediately from the definition of $\Psi$.

Since the degrees of homogeneous elements multiply, it follows that $\Psi(\ell^2(\Lambda^{-1}(g)))\subseteq\ell^2(\Pi^{-1}(g))$ for every $g\in H$. By surjectivity of $\Psi$ and orthogonality of the homogeneous subspaces, these inclusions are equalities.
\end{proof}

\begin{proof}[Proof of Theorem~\ref{thm:limit-groups}]
Let $G$ be a nonabelian limit group and choose an embedding of $G$ into an iterated extension of cyclic centralizers $H=H_m$, where $H_0=F(S)$ and $H_j=H_{j-1}\ast_{\langle r_j\rangle}A_j$ for $j=1,\ldots,m$, as in Corollary~\ref{cor:exact-limit-cocycle}.

Iterating Lemma~\ref{lem:graded-amalgamation}, while leaving the additional free generators from the preceding steps unchanged, we obtain isomorphisms
$$
    L(F(S)\ast A_1\ast\ldots\ast A_j)
    \cong L(H_j\ast F_j)
$$
preserving the gradings over $H_j$.

Adjoining countably many further free generators on both sides, we obtain an isomorphism
$$
    \Psi\colon L(\Gamma)\to L(H\ast F_\infty),
    \qquad
    \Gamma:=F(S)\ast A_1\ast\ldots\ast A_m\ast F_\infty,
$$
preserving the gradings associated with the natural epimorphisms $\Lambda\colon\Gamma\to H$ and $\Pi\colon H\ast F_\infty\to H$.

Consequently, $\Psi$ restricts to an isomorphism $L(\Lambda^{-1}(G))\cong L(\Pi^{-1}(G))$. By \eqref{eq:subgroup-free-product}, the latter algebra is isomorphic to $L(G)\ast L(F_\infty)$.

On the other hand, by the Kurosh subgroup theorem, $\Lambda^{-1}(G)$ is a free product of free abelian groups and a free group. Moreover, since $\Lambda$ sends the additional free generators to $1$, the additional copy of $F_\infty$ is a free factor of $\Lambda^{-1}(G)$.

Since the group von Neumann algebra of every nontrivial free abelian group of finite rank is isomorphic to $L(\ZZ)$, it follows that $L(\Lambda^{-1}(G))\cong L(F_\infty)$. We have thus obtained $L(G)\ast L(F_\infty)\cong L(F_\infty)$. Applying Theorem~\ref{thm:limit-group-absorption} to $G$ and to $F_2$, we conclude that
$$
    L(G)\cong L(F_\infty)\cong L(F_2).
$$
\end{proof}

\section{Free complementation}

\subsection{A free complementation criterion}

\begin{proposition}\label{prop:free-complementation-criterion}
Let $M=M_1\ast\ldots\ast M_n$ be a tracial free product, let $A_i\subseteq M_i$ be von Neumann subalgebras, and put $P:=A_1\ast\ldots\ast A_n$. Let $B\subseteq P$ be a von Neumann subalgebra.

Suppose that there are tracial von Neumann algebras $P\subseteq N'\subseteq N$ and trace-preserving isomorphisms $T\colon P\to N$ and $T'\colon P\to N'$ which take each $A_i$ to a unitary conjugate of itself in the respective target algebra, and such that $N=T(B)\ast N'$.

Then there exist unitaries $v_1,\ldots,v_n\in P$ such that
$$
    M=B\ast v_1M_1v_1^\ast\ast\ldots\ast v_nM_nv_n^\ast.
$$
\end{proposition}

\begin{proof}
Choose unitaries $t_i\in N$ and $t_i'\in N'$ such that $T(A_i)=t_iA_it_i^\ast$ and $T'(A_i)=t_i'A_i(t_i')^\ast$. Pulling back the decomposition $N=T(B)\ast T'(A_1)\ast\ldots\ast T'(A_n)$ by $T$ gives
$$
    P=B\ast v_1A_1v_1^\ast\ast\ldots\ast v_nA_nv_n^\ast,
$$
where $v_i:=T^{-1}(t_i't_i^\ast)\in P$.

Starting with $P$ and successively amalgamating with $M_i$ over $A_i$ gives $M$, by Lemma~\ref{lem:free-product-identities}(2) with $v=1$. Applying the same lemma to the displayed decomposition of $P$ at each step replaces $v_iA_iv_i^\ast$ by $v_iM_iv_i^\ast$.
\end{proof}

\subsection{Proof of Theorem~\ref{thm:main}}

We continue with the notation of Theorem~\ref{thm:main} and put $P:=W^\ast(a_1,\ldots,a_n)$, $w:=W(a_1,\ldots,a_n)$ and $A_i:=W^\ast(a_i)$. Let $c_1,c_2,\ldots$ be free Haar unitaries free from $P$ and put $N':=P\ast W^\ast(c_2,c_3,\ldots)$ and $N:=N'\ast W^\ast(c_1)$.

Apply Theorem~\ref{thm:limit-group-absorption} to $F_n$ with the subgroups $\langle W\rangle$ and $\langle X_i\rangle$. This gives an isomorphism $\Phi\colon P\to N$ fixing $w$ and taking each $A_i$ to a unitary conjugate. Relabelling $c_j$ as $c_{j+1}$ gives another such isomorphism $\Phi'\colon P\to N'$.

By Corollary~\ref{cor:exact-free-cocycle}, Theorem~\ref{thm:direct-flow} and Corollaries~\ref{cor:flow-word} and~\ref{cor:flow-conjugators}, with $s=\arg(c_1)$, there is an automorphism $\beta$ of $P\ast W^\ast(c_1)$ taking $w$ to $c_1w$ and each $A_i$ to a unitary conjugate. Extend $\beta$ by the identity on the remaining free generators.

Put $T:=\beta\circ\Phi$ and $T':=\Phi'$. Since $w\in N'$, Lemma~\ref{lem:free-product-identities}(1) gives $N=W^\ast(c_1w)\ast N'=T(W^\ast(w))\ast N'$. Thus Proposition~\ref{prop:free-complementation-criterion} applies with $B=W^\ast(w)$, yielding the desired conclusion.

\input{section-9}

\section*{Acknowledgements}
M.W. gratefully acknowledges funding by the Deutsche Forschungsgemeinschaft (DFG, German Research Foundation) – Project number 565405322.

\input{bibliography}

\end{document}

%% file: section-9.tex
\section{Free complementation of sums of semicircular elements}\label{sec:semicircular-sums}

We keep the notation of Theorem~\ref{thm:free_complement}, write $A_i:=W^\ast(X_i)$, and let $S$ be a standard semicircular element free from $P$. Put $\widetilde P:=P\ast W^\ast(S)$. In view of Proposition~\ref{prop:free-complementation-criterion}, it suffices to construct a trace-preserving isomorphism $T\colon P\to\widetilde P$ taking $Z$ to $S$ and each $A_i$ to a unitary conjugate of itself.

We proceed in two steps. First we construct an automorphism $\beta$ of $\widetilde P$ taking $Z$ to $S$ and acting on each $A_i$ by unitary conjugation. Then we construct an isomorphism $\Phi\colon P\to\widetilde P$ fixing $Z$ and acting on each $A_i$ by unitary conjugation. The desired isomorphism is $T:=\beta\circ\Phi$. As in \cite{ShlyakhtenkoSemicircular}, the automorphisms used in both constructions are obtained by integrating suitable derivations.

\subsection{Fock space and liberation derivations}

We briefly recall the Fock space representation of $P$. For a word $w$ in the letters $1,2$, the Wick word $W_w$ is defined inductively by $W_\emptyset=1$, $W_i=X_i$ and $W_{ijw}=X_iW_{jw}-\delta_{ij}W_w$. The Wick words form an orthonormal basis of $L^2(P)$, and their linear span is the algebra $P_0:=\CC\langle X_1,X_2\rangle$. The left and right creation operators $\ell_i$ and $r_i$ are defined by $\ell_iW_w=W_{iw}$ and $r_iW_w=W_{wi}$. For $b=(b_1,b_2)\in\RR^2$ we write $\ell_b:=b_1\ell_1+b_2\ell_2$ and $r_b:=b_1r_1+b_2r_2$.

Let $N$ be the number operator on $L^2(P)$, given by $NW_w=|w|W_w$, where $|w|$ denotes the word length of $w$. We denote by $N^{(k)}$ the closure of $\sum_{j=1}^k 1^{\otimes(j-1)}\otimes N\otimes 1^{\otimes(k-j)}$, the positive generator of the semigroup $((e^{-tN})^{\otimes k})_{t\geq 0}$.

We will deal with vectors that are not polynomials in $X_1,X_2$, but whose coefficients in the Wick basis have exponential decay in $L^2$. Recall that a vector $\xi$ in a Hilbert space is called analytic for a self-adjoint operator $A$ if $\xi\in\bigcap_{k=0}^\infty\operatorname{dom}(A^k)$ and $\sum_{k=0}^\infty\|A^k\xi\|t^k/k!<\infty$ for some $t>0$ (see \cite{NelsonAnalyticVectors}). The following characterization is well known (see \cite[Corollary~7.9]{SchmudgenUnbounded}).

\begin{lemma}\label{lem:char_analytic}
If $A$ is a positive self-adjoint operator, then the following conditions are equivalent.
\pn The vector $\xi$ is analytic for $A$.
\pn We have $\xi\in\bigcup_{t>0}\operatorname{ran}(e^{-tA})$.
\pn We have $\xi\in\bigcup_{t>0}\operatorname{dom}(e^{tA})$.
\end{lemma}

For the tensor calculus we identify $L^2(P)\otimes L^2(P)$ with $L^2(\cal Q)$, where $\cal Q:=P\overline\otimes P^{\rm op}$ is equipped with its product trace. We suppress the superscript ${\rm op}$, so that $(x\otimes y)(u\otimes v)=xu\otimes vy$. The $P$-bimodule structure is $p(x\otimes y)q=px\otimes yq$. The involution $\ast$ on $\cal Q$ is given by $(x\otimes y)^\ast=x^\ast\otimes y^\ast$. We also write $(x\otimes y)^\dagger:=y^\ast\otimes x^\ast$, which defines a conjugate-linear multiplicative involution on $\cal Q$ and an antiunitary involution on $L^2(\cal Q)$.

The next observation is a consequence of the operator-valued Haagerup inequality (see \cite[Lemma~3]{NouNoninjectivity}).

\begin{lemma}\label{lem:wick-analytic}
Every analytic vector for $N$ belongs to $C^\ast(1,X_1,X_2)$, and every analytic vector for $N^{(2)}$ belongs to $C^\ast(1,X_1,X_2)\otimes_{\min}C^\ast(1,X_1,X_2)^{\rm op}$.

More precisely, if $V$ is of total Wick degree $l$ in the tensor square, then $\|V\|\leq(l+1)^3\|V\|_2$.
\end{lemma}

\begin{proof}
The scalar Haagerup inequality bounds the operator norm of a vector of Wick degree $l$ by $(l+1)$ times its $L^2$-norm. In the tensor square, first consider a vector $V=\sum_{|w|=j}W_w\otimes y_w$ of bidegree $(j,l-j)$. The operator-valued inequality in the first leg and the scalar inequality in the second give
$$
    \|V\|\leq(j+1)\Big(\sum_w\|y_w\|^2\Big)^{1/2}
    \leq(j+1)(l-j+1)\|V\|_2.
$$
Summing over the bidegrees gives the asserted bound. The two inclusions now follow by Lemma~\ref{lem:char_analytic}, since the homogeneous components of an analytic vector are summable in operator norm by the above estimates.
\end{proof}

We will use that multiplication by a fixed polynomial in either leg preserves analytic vectors: by the Wick product formula it changes the total Wick degree by at most the degree of the polynomial. The same observations apply when there are three free semicircular generators instead of two.

If $\cal M$ is a $P_0$-bimodule, a derivation $\delta\colon P_0\to\cal M$ is uniquely determined by $\delta(X_1),\delta(X_2)$, and these two values can be prescribed arbitrarily since $X_1,X_2$ are algebraically free. The \emph{free difference quotient} $\partial_i\colon P_0\to P_0\otimes P_0$ is the derivation determined by $\partial_i(X_j)=\delta_{ij}1\otimes1$. It has the following universality property (see \cite[(5.4)]{MaiSpeicherDifferential}): for every derivation $\delta\colon P_0\to\cal M$,
$$\eq{eq:free_diff_universal}
    \delta(p)=\sum_{i=1}^2\partial_i(p)\#\delta(X_i).
$$
Here the operation $\#$ is defined by $(p\otimes q)\#m=pmq$. When $\cal M=L^2(\cal Q)$ this operation agrees with multiplication in $\cal Q$ whenever the tensors are bounded.

On the Wick basis the free difference quotients and their adjoints are given by $\partial_i(W_w)=\sum_{w=xiy}W_x\otimes W_y$ and $\partial_i^\ast(W_x\otimes W_y)=W_{xiy}$, where we regard $\partial_i$ as a densely defined operator from $L^2(P)$ to $L^2(\cal Q)$.

For a pair $F=(F_1,F_2)$ of analytic vectors for $N^{(2)}$, we define the derivation $\delta_F\colon P_0\to L^2(\cal Q)$ by $\delta_F(X_i)=X_iF_i-F_iX_i$. If $F_i=1\otimes1$ and $F_j=0$ for $j\neq i$, this is Voiculescu's liberation derivation $\delta_i$ (see \cite{VoiculescuLiberation}). By the Leibniz rule, $\delta_F(x)=\sum_{i=1}^2\delta_i(x)F_i$ for every $x\in P_0$. These derivations extend to the algebraic free product $A_1\ast_{\rm alg}A_2$ by setting $\delta_F(x)=xF_i-F_ix$ for $x\in A_i$.

A derivation $\delta$ with values in $L^2(\cal Q)$ is called \emph{real} if $\delta(x)^\dagger=\delta(x^\ast)$. In particular, $\delta_F$ is real if $F_i^\dagger=-F_i$. If $F_i^\dagger=F_i$, then $i\delta_F$ is real.

\begin{lemma}\label{lem:dom_divergence}
If $U\in L^2(\cal Q)$ is analytic for $N^{(2)}$, then $U\in\operatorname{dom}(\partial_i^\ast)$ and $\partial_i^\ast(U)$ is analytic for $N$, for $i=1,2$.
\end{lemma}

\begin{proof}
The Wick formula shows that $\partial_i$ maps degree $n$ to total degree $n-1$ with norm at most $\sqrt n$. By taking adjoints, $\partial_i^\ast$ maps total degree $n$ to degree $n+1$ with norm at most $\sqrt{n+1}$. The assertion follows by Lemma~\ref{lem:char_analytic}, since multiplication of exponentially decaying $L^2$-coefficients by $\sqrt{n+1}$ preserves exponential decay, possibly with a smaller exponent.
\end{proof}

\begin{lemma}\label{lem:adjoint inner}
Let $\delta\colon P_0\to L^2(\cal Q)$ be a derivation whose values $G_i:=\delta(X_i)$ are analytic for $N^{(2)}$. Then $P_0\otimes P_0\subseteq\operatorname{dom}(\delta^\ast)$, and
$$\eq{eq:semicircular-adjoint}
    \delta^\ast(U)=\sum_{i=1}^2\partial_i^\ast(UG_i^\ast)
    \qquad(U\in P_0\otimes P_0).
$$
In particular, $\delta^\ast(1\otimes1)$ is analytic for $N$.
\end{lemma}

\begin{proof}
By \eqref{eq:free_diff_universal}, for $p\in P_0$ and $U\in P_0\otimes P_0$ we have $\langle\delta(p),U\rangle=\sum_i\langle\partial_i(p),UG_i^\ast\rangle$. Since $UG_i^\ast$ is analytic for $N^{(2)}$, the assertion follows from Lemma~\ref{lem:dom_divergence}.
\end{proof}

\subsection{Construction of an exact derivation}

\begin{proposition}\label{prop:construct_deriv}
There are analytic vectors $F_1,F_2$ for $N^{(2)}$ such that $F_i^\dagger=-F_i$ for $i=1,2$ and
$$\eq{exact}
    \delta_F(Z)=1\otimes1,\qquad \delta_F^\ast(1\otimes1)=Z.
$$
\end{proposition}

\begin{proof}
Let $b:=(-a_2,a_1)$ and $Z':=b_1X_1+b_2X_2$. The elements $Z,Z'$ are free standard semicircular elements. In this new basis, the free difference quotient $\partial_Z$ satisfies $\partial_Z(Z)=1\otimes1$ and $\partial_Z^\ast(1\otimes1)=Z$, but it is not inner on each $A_i$. To rectify this, we seek a derivation $d$ such that $d(Z)=0$, $d^\ast(1\otimes1)=0$, and $\partial_Z-d=\delta_F$ for a pair of analytic vectors $F_1,F_2$.

Put $T_i:=\ell_i\otimes r_i$, $T_b:=\ell_b\otimes r_b$ and $K_0:=(Z\otimes1-1\otimes Z)/2$. For a vector $G\in L^2(\cal Q)$ to be chosen, let $d$ be determined by $d(Z)=0$ and
$$
    d(Z')=(\ell_b^\ast\otimes1-1\otimes r_b^\ast)T_bG
          =(1\otimes r_b-\ell_b\otimes1)G.
$$
If $G$ is analytic for $N^{(2)}$, then $d^\ast(1\otimes1)=0$. Indeed, by Lemma~\ref{lem:adjoint inner} in the basis $Z,Z'$ it suffices to check that $\partial_{Z'}^\ast(d(Z')^\ast)=0$. But $d(Z')^\ast=(1\otimes\ell_b-r_b\otimes1)G^\ast$, and the Wick formula gives $\partial_{Z'}^\ast(r_b\otimes1-1\otimes\ell_b)=0$ on polynomial tensors, hence also on analytic vectors by truncation.

In the original basis we have $d(X_i)=(\ell_i^\ast\otimes1-1\otimes r_i^\ast)T_bG$, and consequently
$$
    (\partial_Z-d)(X_i)=(\ell_i^\ast\otimes1-1\otimes r_i^\ast)(K_0-T_bG).
$$
Since for $H\in L^2(\cal Q)$ we have $X_iH-HX_i=(\ell_i^\ast\otimes1-1\otimes r_i^\ast)(1-T_i)H$, it suffices to solve $(1-T_i)F_i=K_0-T_bG$ for $i=1,2$, with $F_i,G$ analytic for $N^{(2)}$. However, note that $T_i$ has norm one, so that we cannot simply invert $1-T_i$.

We make the ansatz $F_i=(1+T_i)U_i$, which results in the equations $U_i=K_0+T_i^2U_i-T_bG$. Since $T_b^\ast T_i=b_i^2 I$, the orthogonal projection of $(T_i^2U_i)_{i=1}^2$ onto the subspace $\{(T_bG,T_bG):G\in L^2(\cal Q)\}$ is $(T_bG(U),T_bG(U))$, where $G(U):=\frac12\sum_{i=1}^2b_i^2T_iU_i$. Write $C(U)_i:=T_i^2U_i-T_bG(U)$.

Since the ranges of $T_1$ and $T_2$ are orthogonal, we have
$$
    \|CU\|_2^2=\|U\|_2^2-2\|G(U)\|_2^2
    =\sum_i(1-\tfrac12 b_i^4)\|U_i\|_2^2\leq\rho^2\|U\|_2^2,
$$
where $\rho^2:=1-\frac12\min_i b_i^4<1$. Thus $U:=\sum_{j=0}^\infty C^j(K_0,K_0)$ exists in $L^2(\cal Q)^2$ and solves $U_i=K_0+T_i^2U_i-T_bG(U)$.

Both $T_i$ and $T_b$ increase total Wick degree by two, and hence $C$ increases it by four. Since $K_0$ has total degree one, the terms of the series for $U$ have degree $1+4j$ and norm at most $\rho^j\|(K_0,K_0)\|_2$. Choosing $t>0$ such that $e^{4t}\rho<1$ shows that $U_i$ is analytic for $N^{(2)}$, and so are $F_i=(1+T_i)U_i$ and $G=G(U)$. By construction, $\delta_F=\partial_Z-d$ and thus both identities in \eqref{exact} hold.

Finally, replacing $F_i$ by $(F_i-F_i^\dagger)/2$ replaces $\delta_F(x)$ by $(\delta_F(x)+\delta_F(x^\ast)^\dagger)/2$. Since $Z$ is self-adjoint and $1\otimes1$ is fixed by $\dagger$, the two identities in \eqref{exact} are preserved by this replacement.
\end{proof}

\subsection{Integration of derivations and exact rotations}

By the Wick product formula (see \cite[Proposition~5.3.3]{BianeSpeicherWigner}), $(W_x\otimes W_y)\#S=W_{xSy}$, since all contractions at the new letter vanish. Hence the map $U\mapsto U\#S$ is an isometry from $L^2(\cal Q)$ to $L^2(\widetilde P)$, and $(U\#S)^\ast=U^\dagger\#S$. It also maps analytic vectors for $N^{(2)}$ to analytic vectors for the number operator of $\widetilde P$.

The following lemma is a variant of \cite[Appendix, Proposition~21]{ShlyakhtenkoEntropy}, based on \cite[Section~3.8]{VoiculescuCyclomorphy}. Here we allow the implementing vectors $F_i$ to be analytic for the number operator, rather than polynomials.

\begin{lemma}\label{lem:flow}
Let $F_1,F_2$ be analytic vectors for $N^{(2)}$ such that $F_i^\dagger=-F_i$. There is a strongly continuous one-parameter group $(\al_t)_{t\in\RR}$ of trace-preserving automorphisms of $\widetilde P$ whose $L^2$-generator $D$ satisfies
$$\eq{field}
    Dx=(\delta_F(x))\#S\quad(x\in A_1\ast_{\rm alg}A_2),\qquad
    DS=-\delta_F^\ast(1\otimes1).
$$
For each $i=1,2$ there are unitaries $w_i(t)\in\widetilde P$ such that $\al_t(X_i)=w_i(t)X_iw_i(t)^\ast$ and $\|w_i(t)-1\|_2\leq |t|\|F_i\|_2$ for every $t\in\RR$.
\end{lemma}

\begin{proof}
\pnplain Construction of the derivation.

Put $\widetilde P_0:=\CC\langle X_1,X_2,S\rangle$. We use $N$ and $N^{(2)}$ also for the number operators on $L^2(\widetilde P)$ and its tensor square. Extend $\delta_F$ to a derivation $d$ on $\widetilde P_0$ by setting $d(S)=0$. By \eqref{eq:free_diff_universal}, $d(p)=\sum_{i=1}^2\partial_i(p)G_i$, where $G_i:=\delta_F(X_i)=X_iF_i-F_iX_i$. Both $d$ and $\partial_S$ are real.

For $p,q\in\widetilde P_0$ consider the skew-Hermitian form
$$\eq{eq:flow_form}
    \mathfrak b(p,q):=\langle d(p),\partial_Sq\rangle-\langle\partial_Sp,d(q)\rangle.
$$
The Leibniz rules for $d$ and $\partial_S$ imply
$$\eq{eq:flow_leibniz}
    \mathfrak b(pq,r)=\mathfrak b(p,rq^\ast)+\mathfrak b(q,p^\ast r).
$$
Indeed, the terms on the right in which a derivation acts on $r$ give the left-hand side. The mixed terms cancel in pairs by reality and the identity $\langle U,rV^\dagger\rangle=\langle V,U^\dagger r\rangle$, which follows from the antiunitarity of $\dagger$ and $(rV)^\dagger=V^\dagger r^\ast$.

On $L^2(\cal Q)$ the adjoint $\partial_S^\ast$ agrees with the isometry $U\mapsto U\#S$, by the Wick formula. Thus $\mathfrak b(X_i,q)=\langle G_i\#S,q\rangle$. Similarly, $\mathfrak b(S,q)=-\langle1\otimes1,d(q)\rangle=-\sum_{i=1}^2\langle G_i^\ast,\partial_iq\rangle$. Since $G_i^\ast$ is analytic for $N^{(2)}$, the vector representing $\mathfrak b(S,\cdot)$ is $-\sum_i\partial_i^\ast(G_i^\ast)$. By the Wick formula it belongs to $L^2(P)$ and by Lemma~\ref{lem:adjoint inner} it equals $-\delta_F^\ast(1\otimes1)$.

Let $D_0\colon\widetilde P_0\to L^2(\widetilde P)$ be the derivation determined by $D_0X_i=G_i\#S$ and $D_0S=-\delta_F^\ast(1\otimes1)$. The form $\langle D_0p,q\rangle$ also satisfies \eqref{eq:flow_leibniz}. Since the two forms agree on the generators in the first variable, induction gives $\langle D_0p,q\rangle=\mathfrak b(p,q)$ for $p,q\in\widetilde P_0$. Thus $D_0$ is skew-symmetric, in particular $\tau(D_0p)=0$ since $D_0(1)=0$. It is a $\ast$-derivation because $\mathfrak b(p^\ast,q^\ast)=\overline{\mathfrak b(p,q)}$.

By Lemmas~\ref{lem:wick-analytic} and~\ref{lem:adjoint inner}, the images of the generators under $D_0$ are in the operator-norm closure of $\widetilde P_0$. By the Leibniz rule this is also true of the images of all polynomials.

\pnplain Integration.

Let $Q_n$ denote the orthogonal projection onto $\ker(N-n)$ and let $G_i(l)$ be the component of $G_i$ of total Wick degree $l$. We show that for some $C,c>0$,
$$\eq{eq:flow_degrees}
    \|Q_mD_0Q_n\|_{2\to2}\leq C\sqrt{mn}\,e^{-c|m-n|}.
$$
By the Wick formula each free difference quotient maps degree $n\geq1$ to total degree $n-1$ with norm at most $\sqrt n$ and vanishes on constants. By the Wick product formula in each leg, the map $U\mapsto UG_i(l)$ changes total Wick degree by at most $l$. Thus in \eqref{eq:flow_form} only $l\geq|m-n|$ can contribute for $p=Q_np$ and $q=Q_mq$.

By Lemma~\ref{lem:wick-analytic}, $\|UG_i(l)\|_2\leq(l+1)^3\|G_i(l)\|_2\|U\|_2$. By Lemma~\ref{lem:char_analytic} and the Cauchy--Schwarz inequality, $\sum_{l\geq k}(l+1)^3\|G_i(l)\|_2\leq C'e^{-ck}$ for some $C',c>0$. Applying these estimates to both terms of \eqref{eq:flow_form} proves \eqref{eq:flow_degrees}.

Since $\widetilde P_0$ is the algebraic direct sum of the homogeneous Wick spaces, Corollary~\ref{cor:integration-degree-estimate} gives the required group $(\al_t)_{t\in\RR}$ with $L^2$-generator $D=\overline{D_0}$. Moreover, by Proposition~\ref{prop:integration-criterion}, $t\mapsto\al_t(x)$ is continuous in the operator norm for every $x$ in the operator-norm closure of $\widetilde P_0$, and for each polynomial $p$ we have $\frac{d}{dt}\al_t(p)=\al_t(Dp)$ in operator norm.

\pnplain Conjugation estimates.

As in the proof of \cite[v1, Lemma~2.2]{ShlyakhtenkoSemicircular}, put $K_i:=-F_i\#S$. Then $K_i^\ast=-K_i$, $DX_i=[K_i,X_i]$, and $K_i$ is an analytic vector for $N$, hence a norm limit of polynomials. Since $t\mapsto\al_t(K_i)$ is norm continuous, the equation $w_i'(t)=\al_t(K_i)w_i(t)$ with $w_i(0)=1$ has a unique operator-norm differentiable solution in $\widetilde P$. This solution is unitary since $\al_t(K_i)$ is skew-adjoint.

Since $\frac{d}{dt}\al_t(X_i)=[\al_t(K_i),\al_t(X_i)]$, the element $w_i(t)^\ast\al_t(X_i)w_i(t)$ is constant. Thus $\al_t(X_i)=w_i(t)X_iw_i(t)^\ast$ and, by integration and trace preservation, $\|w_i(t)-1\|_2\leq |t|\|K_i\|_2=|t|\|F_i\|_2$.

Normality extends the conjugation formula to $A_i=W^\ast(X_i)$. Differentiating at zero yields $Dx=[K_i,x]=(xF_i-F_ix)\#S$ for $x\in A_i$. Since $U\mapsto U\#S$ is a $P$-bimodule map, the product rule gives \eqref{field} on $A_1\ast_{\rm alg}A_2$.
\end{proof}

As an immediate consequence we obtain the exact rotation.

\begin{corollary}\label{cor:rotation_auto}
There exists a trace-preserving automorphism $\beta$ of $\widetilde P$ and unitaries $u_1,u_2\in\widetilde P$ such that $\beta(Z)=S$ and $\beta(X_i)=u_iX_iu_i^\ast$ for $i=1,2$.
\end{corollary}

\begin{proof}
Applying Lemma~\ref{lem:flow} to $F$ from Proposition~\ref{prop:construct_deriv}, we obtain $DZ=S$ and $DS=-Z$. Thus $\al_t(Z)=(\cos t)Z+(\sin t)S$, and we can take $\beta:=\al_{\pi/2}$ and $u_i:=w_i(\pi/2)$.
\end{proof}

\subsection{Approximate rotations}

We now construct automorphisms fixing $Z$ and taking suitable conjugates of $X_2$ arbitrarily close to $S$, while acting on each $A_i$ by conjugation by a unitary close to $1$ in the tracial norm.

\begin{lemma}\label{lem:criterion}
Let $F_1,F_2$ be analytic vectors for $N^{(2)}$ such that $F_i^\dagger=-F_i$ and $\delta_F(Z)=0$. Suppose that $\eps>0$ and that a standard semicircular element $Y\in A_1\ast_{\rm alg}A_2$ satisfies
$$\eq{goal}
    \max_i\|F_i\|_2+\|\delta_F(Y)-1\otimes1\|_2+\|\delta_F^\ast(1\otimes1)-Y\|_2<\eps.
$$
Then there is a trace-preserving automorphism $\al$ of $\widetilde P$ fixing $Z$, with $\al(X_i)=w_iX_iw_i^\ast$ for unitaries $w_i\in\widetilde P$ satisfying $\|w_i-1\|_2\leq\pi\eps/2$, and $\|\al(Y)-S\|_2\leq2\eps$.
\end{lemma}

\begin{proof}
Apply Lemma~\ref{lem:flow}. The flow $\al_t$ fixes $Z$, and $\|DY-S\|_2,\|DS+Y\|_2<\eps$ by the isometry $U\mapsto U\#S$. Differentiating gives
$$
    \frac{d}{dt}\big(\sin(t)\al_t(Y)+\cos(t)\al_t(S)\big)
    =\sin(t)\al_t(DY-S)+\cos(t)\al_t(DS+Y).
$$
Integrating from $0$ to $\pi/2$ gives the first assertion for $\al:=\al_{\pi/2}$. The estimates for the $w_i$ follow from Lemma~\ref{lem:flow}.
\end{proof}

In the next step we show that we can obtain \eqref{goal} by first approximating an inner derivation. For $x\in P$ we put $J_x:=x\otimes1-1\otimes x$.

\begin{lemma}\label{lem:compare}
Suppose that there is a sequence $(L_{1,n},L_{2,n})$ of pairs of analytic vectors for $N^{(2)}$ with $L_{i,n}^\dagger=L_{i,n}$ and $\delta_{L_n}(Z)=0$, and a sequence $(u_n)$ of finite products of unitaries from $A_1$ and $A_2$ such that the elements $Y_n:=u_nX_2u_n^\ast$ satisfy
$$\eq{imitate}
    \max_i\|L_{i,n}\|_2+\|\delta_{L_n}^\ast(1\otimes1)\|_2+\|\delta_{L_n}(Y_n)-J_{Y_n}\|_2\longrightarrow0.
$$
Then for every $\eps>0$ there exist $Y$ among the $Y_n$ and analytic vectors $F_1,F_2$ for $N^{(2)}$ with $F_i^\dagger=-F_i$ and $\delta_F(Z)=0$ such that \eqref{goal} holds.
\end{lemma}

\begin{proof}
Write $E_1:=\id\otimes\tau$ and $E_2:=\tau\otimes\id$ for the partial traces, identifying their values with elements of $P$. For every $\eps'>0$ we claim that there exists an odd real polynomial $p$ such that
$$\eq{inverse}
    \|J_Yp(J_Y)-1\otimes1\|_2+\|(E_1-E_2)p(J_Y)-Y\|_2<\eps'
$$
for every standard semicircular element $Y$ of $P$. Note that both terms depend only on the distribution of $Y$.

First use $f_h(t):=t/(t^2+h^2)$ in place of $p$. As $h\downarrow0$, the first term goes to zero by dominated convergence and atomlessness of the semicircle distribution $\mu$. For the second, if we realize $Y$ as $\id_{[-2,2]}$, then
$$
    ((E_1-E_2)f_h(J_Y))(s)=2\int f_h(s-t)\,d\mu(t)
    =2\Re G_\mu(s+ih)\longrightarrow s
$$
uniformly on $[-2,2]$ by the semicircle Cauchy transform formula (see \cite[Section~3.1, Example~7]{MingoSpeicherRandomMatrices}), as in \cite[v1, proof of Lemma~3.3]{ShlyakhtenkoSemicircular}. Now the claim follows by approximating $f_h$ uniformly by odd polynomials on $[-4,4]$.

Fix such a polynomial $p$. The derivation $D_n\colon A_1\ast_{\rm alg}A_2\to L^2(\cal Q)$ given by $D_n(x):=i(\delta_{L_n}(x)-J_x)$ is real, with $D_n^\ast(1\otimes1)=-i\delta_{L_n}^\ast(1\otimes1)$ on the polynomial domain, and $\|D_n(Y_n)\|_2\to0$. We can choose self-adjoint $y_n\in P_0$ with $\|y_n\|\leq2$ and $\|y_n-Y_n\|_2+\|D_n(y_n)\|_2\to0$. Indeed, approximate the finitely many unitary factors of $u_n$ by polynomial contractions in the respective $X_i$, using Kaplansky's density theorem. On each $A_i$ the derivation $D_n$ is bounded with respect to the tracial norm, since it is of the form $x\mapsto i(x(L_{i,n}-1\otimes1)-(L_{i,n}-1\otimes1)x)$. The product rule and tracial continuity of multiplication on norm-bounded sets give the assertion by approximating $Y_n$ by the corresponding polynomial conjugations of $X_2$.

Put $G_n:=p(J_{y_n})$ and $F_{i,n}:=L_{i,n}G_n$. The $F_{i,n}$ are analytic for $N^{(2)}$ and $F_{i,n}^\dagger=-F_{i,n}$ since $G_n^\dagger=-G_n$. Moreover, $\delta_{F_n}(Z)=\delta_{L_n}(Z)G_n=0$. Since $\|G_n\|$ is bounded and $\|G_n-p(J_{Y_n})\|_2\to0$ by continuity of polynomial evaluation on bounded sets, we have by \eqref{imitate}
$$
    \max_i\|F_{i,n}\|_2+\|\delta_{F_n}(Y_n)-J_{Y_n}p(J_{Y_n})\|_2\longrightarrow0.
$$

To control $\delta_{F_n}^\ast(1\otimes1)$, note that $\delta_{F_n}(x)=xG_n-G_nx-iD_n(x)G_n$. Since $G_n^\ast=G_n$, taking the adjoint on $1\otimes1$ gives $\delta_{F_n}^\ast(1\otimes1)=(E_1-E_2)G_n+iD_n^\ast(G_n)$. Here we use $\langle xG_n-G_nx,1\otimes1\rangle=\langle x,(E_1-E_2)G_n\rangle$ and $\langle D_n(x)G_n,1\otimes1\rangle=\langle D_n(x),G_n\rangle$.

The adjoint formula for real derivations (see \cite[Lemma~12]{DabrowskiFreeSPDE}) gives, for all nonnegative integers $k,l$,
$$
    \ml
    D_n^\ast(y_n^k\otimes y_n^l)=y_n^kD_n^\ast(1\otimes1)y_n^l\\
    -E_1(D_n(y_n^k))y_n^l-y_n^kE_2(D_n(y_n^l)).
$$
Every term tends to zero in $L^2$, by the uniform bound on $\|y_n\|$, the Leibniz rule and the estimates on $D_n(y_n)$ and $D_n^\ast(1\otimes1)$. Thus $\|D_n^\ast(G_n)\|_2\to0$, and we obtain $\|\delta_{F_n}^\ast(1\otimes1)-(E_1-E_2)p(J_{Y_n})\|_2\to0$.

Altogether, \eqref{goal} follows by first choosing $\eps'$ small enough in \eqref{inverse}, and then choosing $n$ sufficiently large.
\end{proof}

For $n\geq1$ let $\cal H_n\subseteq L^2(P)$ be the closed span of reduced products of $n$ centered elements, alternating between $A_1$ and $A_2$, and put $\cal H_0:=\CC1$. Thus $L^2(P)=\bigoplus_{n\geq0}\cal H_n$ is the usual free product decomposition. We call $n$ the reduced length, to distinguish it from Wick degree.

\begin{lemma}\label{lem:div_bound}
For every pair $G=(G_1,G_2)$ of analytic vectors for $N^{(2)}$ there exists $C_G>0$ such that
$$
    \|\delta_{GV}^\ast(1\otimes1)\|_2\leq C_G\|V\|_2
$$
for every polynomial tensor $V\in P_0\otimes P_0$ belonging to $\bigoplus_{n\geq0}\cal H_n\otimes\cal H_n$, where $GV:=(G_1V,G_2V)$.
\end{lemma}

\begin{proof}
Let $\Pi_n$ be the orthogonal projection onto $\cal H_n$. By definition of the liberation derivation, a reduced word contributes at most one term for each cut between consecutive letters, with the two end cuts allowed. It follows that $\|(\Pi_k\otimes\Pi_l)\delta_i(x)\|_2\leq\|\Pi_{k+l}x\|_2$.

Let $Q_m$ denote the orthogonal projection of $L^2(\cal Q)$ onto $\bigoplus_{|k-l|\leq m}\cal H_k\otimes\cal H_l$. By orthogonality and the previous bound, $\|Q_m\delta_i(x)\|_2^2\leq\sum_{|k-l|\leq m}\|\Pi_{k+l}x\|_2^2\leq(m+1)\|x\|_2^2$.

If $G_i(m)$ denotes the component of $G_i$ of total Wick degree $m$, then $V^\ast G_i(m)^\ast\in\operatorname{ran}(Q_m)$. Indeed, a tensor Wick word of total degree $m$ changes the reduced lengths of the two legs by a total of at most $m$. The relation between $\delta_{GV}$ and the liberation derivations now gives
$$
    \ml
    |\langle\delta_{GV}(x),1\otimes1\rangle|\leq\sum_{i=1}^2\sum_{m=0}^\infty|\langle\delta_i(x),V^\ast G_i(m)^\ast\rangle|\\
    \leq\sum_{i=1}^2\sum_{m=0}^\infty\|Q_m\delta_i(x)\|_2\|G_i(m)\|\|V\|_2\\
    \leq\|x\|_2\|V\|_2\sum_{i=1}^2\sum_{m=0}^\infty(m+1)^{7/2}\|G_i(m)\|_2,
$$
where the last inequality uses Lemma~\ref{lem:wick-analytic}. The final series converges by analyticity of $G_i$. The claim follows by duality.
\end{proof}

\begin{proposition}\label{prop:rotate}
For every $\eps>0$ there is a trace-preserving automorphism $\al$ of $\widetilde P$ fixing $Z$, with $\al(X_i)=w_iX_iw_i^\ast$ for unitaries $w_i\in\widetilde P$, and a conjugate $Y$ of $X_2$ in $P$ such that $\max_i\|w_i-1\|_2+\|S-\al(Y)\|_2<\eps$.
\end{proposition}

\begin{proof}
We verify \eqref{imitate} with $L=(G_1V,G_2V)$ as in Lemma~\ref{lem:div_bound}. The sum of the two liberation derivations is $x\mapsto J_x$, so
$$\eq{split}
    \delta_G(x)=xG_2-G_2x+\delta_1(x)(G_1-G_2).
$$
The first term stays bounded on conjugates of $X_2$ for fixed $G$. We will amplify the second term by a long conjugation.

We want $\delta_G(Z)=0$ and $G_1-G_2$ close to $1\otimes1$. Start from $(1\otimes1,0)$ and subtract a multiple of a pair of implementing tensors giving the exact value $1\otimes1$ at $Z$, with their difference small. For this, take the odd polynomial $q_r$ given by $tq_r(t)=1-(1-t^2/16)^r$. Let $F$ be the pair from Proposition~\ref{prop:construct_deriv} and set
$$
    \ml
    E:=1\otimes1-J_Zq_r(J_Z),\qquad \widehat F_i:=q_r(J_Z)+F_iE,\\
    G_i:=\delta_{i1}1\otimes1-\widehat F_i a_1J_{X_1}.
$$
Indeed, $\delta_{\widehat F}(Z)=J_Zq_r(J_Z)+E=1\otimes1$ by \eqref{exact}, so $\delta_G(Z)=0$. Each $G_i$ is analytic for $N^{(2)}$ and $G_i^\dagger=G_i$ because $\widehat F_i^\dagger=-\widehat F_i$ and $J_{X_1}^\dagger=-J_{X_1}$. Since $E=(1\otimes1-J_Z^2/16)^r\to0$ in $L^4$ by atomlessness, we obtain
$$
    Q:=G_1-G_2-1\otimes1=-(F_1-F_2)Ea_1J_{X_1}\longrightarrow0
    \qquad\text{in }L^4.
$$

Choose Haar unitaries $U_i\in A_i$ using the distribution functions of $X_i$. For $1\leq j\leq m$ set $r_j:=(m+2)^j-(m+2)^{j-1}$, $s_{2j-1}:=U_1^{r_j}$ and $s_{2j}:=U_2^{r_j}$. Write $u_j:=s_1\ldots s_j$, $u_0:=1$, $u:=u_{2m}$, $Y:=uX_2u^\ast$ and $\Delta(v):=v\otimes v^\ast$. Only odd letters contribute to $\delta_1(u)$. By the product rule and $\delta_1(X_2)=0$,
$$
    -\delta_1(u)u^\ast=\sum_{j=0}^{2m-1}(-1)^j\Delta(u_j)=:\sqrt{2m}\,R,
    \qquad\delta_1(Y)=\sqrt{2m}\,J_YR,
$$
where multiplication by $u^\ast$ on the left-hand side is the right bimodule action.

Since $\Delta$ is multiplicative on unitaries and $(\tau\otimes\tau)(\Delta(v))=|\tau(v)|^2$, the elements $\Delta(U_1),\Delta(U_2)$ are free Haar unitaries. Thus $R$ has the law of the normalized signed sum in \cite[v1, proof of Lemma~3.2, pp.~15--17]{ShlyakhtenkoSemicircular}. There $R$ converges in $\ast$-moments to a standard circular element. In particular, $\|R\|_4$ stays bounded and the laws of $RR^\ast$ converge weakly to the law of $X_1^2$.

For $\lambda>0$ put $b:=R^\ast(\lambda+RR^\ast)^{-1}$ and $V:=b/\sqrt{2m}$. Then $\|b\|\leq1/(2\sqrt\lambda)$ and
$$
    \ml
    \|1\otimes1-Rb\|_2=\|\lambda(\lambda+RR^\ast)^{-1}\|_2\\
    \xrightarrow[m\to\infty]{}\|\lambda(\lambda+X_1^2)^{-1}\|_2\xrightarrow[\lambda\downarrow0]{}0.
$$
For $L_i:=G_iV$, equation \eqref{split} gives $\delta_L(Y)-J_Y=J_Y[G_2V+(Rb-1\otimes1)+RQb]$. By H\"older's inequality, $\|RQb\|_2\leq\|R\|_4\|Q\|_4\|b\|$ (see \cite[Theorem~4.2(i)]{FackKosaki}).

Choose $\lambda$ small, then $G$ with $\|Q\|_4$ small, then $m$ large. This makes the error arbitrarily small. For fixed $\lambda,G$ we also have $(\max_i\|G_i\|+C_G)\|V\|_2\to0$ as $m\to\infty$.

Approximating the resolvent by real polynomials shows that $V$ is a norm limit of real linear combinations of $\Delta(v)$ for words in $U_i^{\pm1}$. Each such $v$ reduces to an alternating product of centered powers of the $U_i$. Thus $V^\dagger=V$ and $V\in\bigoplus_{n\geq0}\cal H_n\otimes\cal H_n$. Both properties survive truncation in total Wick degree: the reduced length of a Wick word is its number of maximal runs of one letter.

At fixed $m,G$, replacing $V$ by such a truncation changes $(\delta_G(Y))V$ arbitrarily little in $L^2$, since $\delta_G(Y)$ is bounded, and does not increase $\|V\|_2$. With this polynomial tensor $V$, the $L_i=G_iV$ are analytic for $N^{(2)}$, $L_i^\dagger=L_i$, $\delta_L(Z)=0$, and $\|\delta_L^\ast(1\otimes1)\|_2\leq C_G\|V\|_2$ by Lemma~\ref{lem:div_bound}. Taking a sequence of choices with errors tending to zero gives \eqref{imitate}. We conclude by applying Lemmas~\ref{lem:compare} and~\ref{lem:criterion} with sufficiently small tolerance.
\end{proof}

\subsection{Proof of Theorem~\ref{thm:free_complement}}

\begin{proof}[Proof of Theorem~\ref{thm:free_complement}]
Apply Lemma~\ref{lem:successive-approximation} in its tracial-norm version (Remark~\ref{rem:successive-approximation}) to the inclusion $P\subseteq\widetilde P$, with generating sets $\{X_1,X_2\}$ and $\{S\}$ and additional subalgebras $W^\ast(Z),A_1,A_2$. Proposition~\ref{prop:rotate} establishes the required hypotheses: $\|\al(X_i)-X_i\|_2\leq4\|w_i-1\|_2$ and $\operatorname{dist}_2(S,\al(P))\leq\|S-\al(Y)\|_2$, while $\al$ fixes $W^\ast(Z)$ and acts on each $A_i$ by conjugation by $w_i$.

We obtain a trace-preserving isomorphism $\Phi\colon P\to\widetilde P$ fixing $Z$ and taking each $A_i$ to a unitary conjugate. Let $\beta$ be the automorphism given by Corollary~\ref{cor:rotation_auto}. Then $T:=\beta\circ\Phi$ takes $Z$ to $S$ and each $A_i$ to a unitary conjugate. Since $\widetilde P=T(W^\ast(Z))\ast P$, Proposition~\ref{prop:free-complementation-criterion} applies with $N'=P$, $N=\widetilde P$, $B=W^\ast(Z)$ and $T'=\id_P$.
\end{proof}

\begin{proof}[Proof of Corollary~\ref{cor:semicircular-sums}]
Partition $J$ into two subsets $J_1,J_2$ such that $a_i:=(\sum_{j\in J_i}t_j^2)^{1/2}>0$ for $i=1,2$. Then $Y_i:=a_i^{-1}\sum_{j\in J_i}t_jX_j$ is a standard semicircular element of $N_i:=\ast_{j\in J_i}M_j$. The sums converge in operator norm, since the norm of every finite semicircular sum is twice the Euclidean norm of its coefficients. Apply Theorem~\ref{thm:free_complement} to $N_1,N_2$ and $Y_1,Y_2$, with the unit vector proportional to $(a_1,a_2)$. The resulting free decomposition shows that $W^\ast(a_1Y_1+a_2Y_2)$ is freely complemented.
\end{proof}

%% file: free-factors-note.bbl
\begin{thebibliography}{99}

\bibitem{AIMFreeAnalysis}
\emph{Problems from the workshop Free Analysis},
American Institute of Mathematics, 2006.
\href{https://aimath.org/WWN/freeanalysis/freeanalysis.pdf}{Available online}.

\bibitem{BekkaHarpeValette}
B.~Bekka, P.~de la Harpe and A.~Valette,
\emph{Kazhdan's Property (T)},
New Mathematical Monographs, vol.~11,
Cambridge University Press, Cambridge, 2008.

\bibitem{BianeSpeicherWigner}
P.~Biane and R.~Speicher,
\emph{Stochastic calculus with respect to free Brownian motion and analysis on Wigner space},
Probab. Theory Related Fields \textbf{112} (1998), 373--409.

\bibitem{BoschertDavisHiatt}
N.~Boschert, E.~Davis and P.~Hiatt,
\emph{A class of freely complemented von Neumann subalgebras of $LF_n$},
International Mathematics Research Notices 2026 (2026), no.~4, rnag028.

\bibitem{BoutonnetCarderi}
R.~Boutonnet and A.~Carderi,
\emph{Maximal amenable subalgebras of von Neumann algebras associated with hyperbolic groups},
Math. Ann. \textbf{367} (2017), 1199--1216.
\href{https://doi.org/10.1007/s00208-016-1419-9}{DOI:10.1007/s00208-016-1419-9}.

\bibitem{BoutonnetPopa}
R.~Boutonnet and S.~Popa,
\emph{Maximal amenable MASAs of radial type in the free group factors},
\href{https://arxiv.org/abs/2302.13355}{arXiv:2302.13355}.

\bibitem{BRTrace}
O.~Bratteli and D.~W.~Robinson,
\emph{Unbounded derivations and invariant trace states},
Comm. Math. Phys. \textbf{46} (1976), 31--35.

\bibitem{BratteliRobinson}
O. Bratteli and D. W. Robinson,
\emph{Operator Algebras and Quantum Statistical Mechanics 1:
$C^\ast$- and $W^\ast$-Algebras, Symmetry Groups,
Decomposition of States},
2nd ed., Springer-Verlag, Berlin, 1987.

\bibitem{Brown}
K.~S. Brown,
\emph{Cohomology of Groups},
Graduate Texts in Mathematics, vol.~87,
Springer-Verlag, New York, 1982.

\bibitem{CadilhacRicard}
L.~Cadilhac and E.~Ricard,
\emph{Sums of free variables in fully symmetric spaces},
Proc. Lond. Math. Soc. \textbf{122} (2021), no.~5, 724--744.

\bibitem{CartanEilenberg}
H.~Cartan and S.~Eilenberg,
\emph{Homological Algebra},
Princeton Mathematical Series, vol.~19,
Princeton University Press, Princeton, 1956.

\bibitem{DabrowskiFreeSPDE}
Y.~Dabrowski,
\emph{A free stochastic partial differential equation},
Ann. Inst. Henri Poincar\'e Probab. Stat. \textbf{50} (2014), 1404--1455.

\bibitem{DabrowskiIoana}
Y.~Dabrowski and A.~Ioana,
\emph{Unbounded derivations, free dilations, and indecomposability results for $\mathrm{II}_1$ factors},
Trans. Amer. Math. Soc. \textbf{368} (2016), 4525--4560.

\bibitem{HarpeVoiculescu}
P.~de la Harpe and D.~Voiculescu,
\emph{A problem on the $\mathrm{II}_1$-factors of Fuchsian groups},
Ast\'erisque \textbf{232} (1995), 155--158.

\bibitem{DykemaFreeProducts}
K.~Dykema,
\emph{Free products of hyperfinite von Neumann algebras and free dimension},
Duke Math. J. \textbf{69} (1993), no.~1, 97--119.

\bibitem{FackKosaki}
T.~Fack and H.~Kosaki,
\emph{Generalized $s$-numbers of $\tau$-measurable operators},
Pacific J. Math. \textbf{123} (1986), 269--300.

\bibitem{JaikinLopezAlvarez}
A.~Jaikin-Zapirain and D.~L\'opez-\'Alvarez,
\emph{The strong Atiyah and L\"uck approximation conjectures for one-relator groups},
Math. Ann. \textbf{376} (2020), 1741--1793.

\bibitem{MaiSpeicherDifferential}
T.~Mai and R.~Speicher,
\emph{A note on the free and cyclic differential calculus},
J. Operator Theory \textbf{85} (2021), 183--215.

\bibitem{MingoSpeicherRandomMatrices}
J.~A. Mingo and R.~Speicher,
\emph{Free Probability and Random Matrices},
Fields Institute Monographs, vol.~35, Springer, 2017.

\bibitem{NelsonAnalyticVectors}
E.~Nelson,
\emph{Analytic vectors},
Ann. of Math. (2) \textbf{70} (1959), 572--615.

\bibitem{NouNoninjectivity}
A.~Nou,
\emph{Non injectivity of the $q$-deformed von Neumann algebra},
Math. Ann. \textbf{330} (2004), 17--38.

\bibitem{OpenAI}
OpenAI,
\emph{An isomorphism of the free group factors},
preprint, 2026.
\href{https://github.com/openai/math/tree/main/preprints/An-isomorphism-of-the-free-group-factors-September-23-2026}{OpenAI Math Release}.

\bibitem{OzawaSolid}
N.~Ozawa,
\emph{Solid von Neumann algebras},
Acta Math. \textbf{192} (2004), 111--117.

\bibitem{PopaMaximal}
S.~Popa,
\emph{Maximal injective subalgebras in factors associated with free groups},
Adv. Math. \textbf{50} (1983), no.~1, 27--48.

\bibitem{PopaCoarseDecomposition}
S.~Popa,
\emph{Coarse decomposition of $\mathrm{II}_1$ factors},
Duke Math. J. \textbf{170} (2021), no.~14, 3073--3110.

\bibitem{PopaConundrum}
S.~Popa,
\emph{The free group factors conundrum},
lecture slides, G\"oteborg, June 19, 2024.
\href{https://www.math.ucla.edu/~popa/Talks/Rordam_Sweden_2024.pdf}{Available online}.

\bibitem{ReedSimonII}
M.~Reed and B.~Simon,
\emph{Methods of Modern Mathematical Physics II:
Fourier Analysis, Self-Adjointness},
Academic Press, 1975.

\bibitem{SchmudgenUnbounded}
K.~Schm\"udgen,
\emph{Unbounded Self-adjoint Operators on Hilbert Space},
Graduate Texts in Mathematics, vol.~265, Springer, 2012.

\bibitem{ShlyakhtenkoEntropy}
D.~Shlyakhtenko,
\emph{Lower estimates on microstates free entropy dimension},
Anal. PDE \textbf{2} (2009), 119--146.

\bibitem{ShlyakhtenkoFuchsian}
D.~Shlyakhtenko,
\emph{On the $\mathrm{II}_1$ factors of Fuchsian groups},
preprint, 2026, \href{https://arxiv.org/abs/2609.11074}{arXiv:2609.11074}.

\bibitem{ShlyakhtenkoSemicircular}
D.~Shlyakhtenko,
\emph{On the isomorphism of semicircular algebras: Free complementation in free group factors},
preprint, 2026, \href{https://arxiv.org/abs/2610.19590v2}{arXiv:2610.19590v2}; earlier version:
\href{https://arxiv.org/abs/2610.19590v1}{arXiv:2610.19590v1}.

\bibitem{VoiculescuLiberation}
D.~Voiculescu,
\emph{The analogues of entropy and of Fisher's information measure in free probability theory. VI. Liberation and mutual free information},
Adv. Math. \textbf{146} (1999), 101--166.

\bibitem{VoiculescuCyclomorphy}
D. Voiculescu,
\emph{Cyclomorphy},
International Mathematics Research Notices 2002 (2002), no.~6, 299--332.

\bibitem{WiltonHall}
H.~Wilton,
\emph{Hall's theorem for limit groups},
Geom. Funct. Anal. \textbf{18} (2008), 271--303.

\end{thebibliography}
